\documentclass[11pt,reqno]{amsart}
\usepackage{amsmath, amsthm, amssymb, amsfonts}
\usepackage{amsthm}
\usepackage{aliascnt}
\usepackage{hyperref}
\usepackage{cleveref}
\numberwithin{equation}{section}
\usepackage{mathtools}
\usepackage{mathrsfs}
\usepackage{amscd, tikz-cd}
\usepackage{ulem}
\usepackage{xcolor}
\usepackage[nounderscore]{syntax}
\usepackage{braket}
\usepackage{fullpage}
\usepackage{graphicx}%
\usepackage{multirow}%
\usepackage{amsmath,amssymb,amsfonts}%
\usepackage{amsthm}
\usepackage{mathrsfs}%
\usepackage[title]{appendix}%
\usepackage{xcolor}%
\usepackage{textcomp}%
\usepackage{manyfoot}%
\usepackage{booktabs}%
\usepackage{algorithm}%
\usepackage{algorithmicx}%
\usepackage{algpseudocode}%
\usepackage{listings}%
\usepackage{mathrsfs}
\usepackage{cleveref}
\usepackage[T1]{fontenc} 
\usepackage[strings]{underscore}
\makeatletter
\newcommand*{\da@rightarrow}{\mathchar"0\hexnumber@\symAMSa 4B }
\newcommand*{\da@leftarrow}{\mathchar"0\hexnumber@\symAMSa 4C }

\usepackage{geometry}

\def\lla{\ll_{abs}}

\def\Z{\mathbb{Z}}
\def\Q{\mathbb{Q}}

\def\det{\operatorname{det}}

\def\Z{\mathbb Z}

\def\Q{\mathbb Q}
\def\R{\mathbb R}
\def\C{\mathbb C}

\def\cE{\mathcal E}

\def\cS{\mathcal S}

\def\Z{\mathbb Z}

\def\Q{\mathbb Q}
\def\R{\mathbb R}
\def\C{\mathbb C}

\def\deg{\operatorname{deg}}
\def\det{\operatorname{det}}

\def\End{\operatorname{End}}

\def\id{\operatorname{id}}

\def\dim{\operatorname{dim}}
\def\disc{\operatorname{disc}}

\def\exp{\operatorname{exp}}

\def\log{\operatorname{log}}

\def\ord{\operatorname{ord}}

\usepackage{microtype}

\newcommand{\kommentar}[1]{}

\def\Z{\mathbb{Z}}
\def\Q{\mathbb{Q}}

\def\det{\operatorname{det}}

\def\Norm{\mathrm{N}}

\newcommand{\cal}[1]{\mathcal{#1}}

\newtheorem{theorem}{Theorem}[section]

\newaliascnt{lemma}{theorem}
\newtheorem{lemma}[lemma]{Lemma}
\aliascntresetthe{lemma}

\newaliascnt{proposition}{theorem}

\aliascntresetthe{proposition}

\newaliascnt{corollary}{theorem}
\newtheorem{corollary}[corollary]{Corollary}
\aliascntresetthe{corollary}

\newaliascnt{conjecture}{theorem}

\aliascntresetthe{conjecture}

\newaliascnt{hypothesis}{theorem}

\aliascntresetthe{hypothesis}

\newaliascnt{remark}{theorem}
\newtheorem{remark}[remark]{Remark}
\aliascntresetthe{remark}

\newaliascnt{example}{theorem}

\aliascntresetthe{example}

\newaliascnt{note}{theorem}

\aliascntresetthe{note}

\newaliascnt{definition}{theorem}
\newtheorem{definition}[definition]{Definition}
\aliascntresetthe{definition}

\newaliascnt{prop}{theorem}
\newtheorem{prop}[prop]{Proposition}
\aliascntresetthe{prop}

\newaliascnt{lem}{theorem}
\newtheorem{lem}[lem]{Lemma}
\aliascntresetthe{lem}

\newaliascnt{cor}{theorem}

\aliascntresetthe{cor}

\newaliascnt{conj}{theorem}

\aliascntresetthe{conj}

\crefname{theorem}{theorem}{theorems}
\Crefname{theorem}{Theorem}{Theorems}

\crefname{lemma}{lemma}{lemmas}
\Crefname{lemma}{Lemma}{Lemmas}

\crefname{proposition}{proposition}{propositions}
\Crefname{proposition}{Proposition}{Propositions}

\crefname{corollary}{corollary}{corollaries}
\Crefname{corollary}{Corollary}{Corollaries}

\crefname{conjecture}{conjecture}{conjectures}
\Crefname{conjecture}{Conjecture}{Conjectures}

\crefname{hypothesis}{hypothesis}{hypotheses}
\Crefname{hypothesis}{Hypothesis}{Hypotheses}

\crefname{remark}{remark}{remarks}
\Crefname{remark}{Remark}{Remarks}

\crefname{example}{example}{examples}
\Crefname{example}{Example}{Examples}

\crefname{note}{note}{notes}
\Crefname{note}{Note}{Notes}

\crefname{definition}{definition}{definitions}
\Crefname{definition}{Definition}{Definitions}

\crefname{prop}{proposition}{propositions}
\Crefname{prop}{Proposition}{Propositions}

\crefname{lem}{lemma}{lemmas}
\Crefname{lem}{Lemma}{Lemmas}

\crefname{cor}{corollary}{corollaries}
\Crefname{cor}{Corollary}{Corollaries}

\crefname{conj}{conjecture}{conjectures}
\Crefname{conj}{Conjecture}{Conjectures}

 \newcommand{\comment}[1]{}

\title{Lower bound for primes of isogenous reduction of elliptic
curves}
\author[David]{Chantal David}
\address{Montreal, Canada}
\email{chntl.david@gmail.com}
\author[Yu]{Yu Fu}
\address{Max Planck Institute for Mathematics, Bonn, Germany}
\email{yfu@mpim-bonn.mpg.de}
\author[Wang]{Tian Wang}
\address{Max Planck Institute for Mathematics, Bonn, Germany}
\email{tianwmath@gmail.com}

\begin{document}
\begin{abstract}
Let $E$ and $E'$ be elliptic curves over a number field. We prove that, for every $0<\eta<1/2$, the number of finite places of norm at most $x$ at which both curves have good reduction and their reductions are geometrically isogenous is bounded below by a positive constant times $(\log\log x)^\eta$ for sufficiently large $x$.

\end{abstract}

\maketitle

\section{Introduction}

It is a classical problem to determine when two elliptic curves
that are not isogenous in characteristic zero become isogenous
upon reduction modulo a prime. This question is closely related to several central themes in
arithmetic geometry,  distribution of Frobenius
elements, isogeny criteria, and arithmetic intersections of
Hecke correspondences
\cite{FoMu1996,KuPaRa2016,
Charles,CoHiWa2024}.
Moreover, the related computational problem of constructing
isogenies between elliptic curves over finite fields plays
a fundamental role in isogeny-based cryptography
\cite{Galbraith1999,GaVe2018,Castrycketl2018}.

Let $K$ be a number field with $d_K = [K:\Q]$, and let $E$ and $E'$ be elliptic curves over $K$
that are not geometrically isogenous, i.e. not isogenous over $\overline{K}$. Throughout this paper, isogenous always means geometrically isogenous, unless otherwise mentioned. Let $\Sigma_K$ denote
the set of finite places of $K$, 
and
let $\Sigma_K^{\rm good}$
denote the set of finite places at which both curves have good
reduction. For each $v\in\Sigma_K^{\rm good}$, denote by
$E_{v,0}$ and $E'_{v,0}$ the reductions of $E$
and $E'$ modulo $v$, respectively. 

When both curves are without complex multiplication, their reductions remain geometrically non-isogenous
for a density-one set of places $v\in\Sigma_K^{\rm good}$ by Faltings's Isogeny Theorem (see, e.g., \cite{CoHiWa2024} for an explicit upper bound on the exceptional set).
In the CM case, simultaneous supersingular reduction provides
a natural source of primes at which the reductions become geometrically isogenous. In particular, when $K=\Q$ and the two curves have distinct CM fields, Deuring's criterion
and the Chebotarev density theorem imply that such primes have positive density \cite[Remark 1.3]{AsLiWaXi2025}. 

A striking complementary result is that the exceptional set is always infinite. Indeed, Charles \cite{Charles} proved that, for any two elliptic curves over a number field, there exist infinitely many finite places $v$ at which their reductions are geometrically isogenous.  It is therefore natural to ask if one can give a quantitative version of this result.  We write $E_{v,0}\sim E'_{v,0}$ if these curves are  isogenous, and $E_{v,0}\sim_N E'_{v,0}$ if there is a cyclic isogeny  of degree $N$ between them. Let
\[
\begin{aligned}
\mathcal S_{E,E'}&=\{v\in\Sigma_K^{\rm good}:E_{v,0}\sim E'_{v,0}\},\\
\mathcal S_{E,E'}(x)&=\{v\in\mathcal S_{E,E'}:\Norm v\le x\},\\
\mathcal S_{E,E',N}&=\{v\in\Sigma_K^{\rm good}:E_{v,0}\sim_N E'_{v,0}\}.
\end{aligned}
\]
We also define $\cS_{0} \subseteq\Sigma_K^{\rm{good}}$ to be a finite set containing
every place in $\Sigma_K^{\rm good}$ lying above
$2$ or $3$, or ramified in $K/\Q$.
We remark that if $E$ and $E'$ are not geometrically isogenous,
then $\mathcal S_{E,E',N}$ is finite for every
positive integer $N$.

With this notation, we have $S_{E,E'}(x)\to\infty$ as $x\to\infty$ by \cite{Charles}. Using the Hasse--Weil bound and the Lang--Trotter heuristics, one expects that
\[
S_{E,E'}(x)\sim C_{E, E'}\frac{x^{1/2}}{\log x}
\]
for some absolute constant $C_{E, E'}\ge 0$ (see also \cite[p. 2040]{Charles}).

Our main result provides a quantitative strengthening
of Charles's theorem.
\begin{theorem}\label{theorem:main-theorem}
Let $E,E'$ be elliptic curves over a number field $K$,
and let $\cS_0$ be as above.
For every $0<\eta<1/2$, there are constants $c>0$ and $x_0$,
depending on $E,E',K,\cS_0$, and $\eta$, such that
\[|\mathcal S_{E,E'}(x)|
\ge c(\log\log x)^\eta\] for \(x\ge x_0\).
\end{theorem}

Our result is reminiscent of the breakthrough work of Elkies \cite{elkies} who showed that every elliptic curve over $\Q$ has infinitely many supersingular primes, and that the number of such primes $p \leq x$ is $\gg_E \log{\log{x}}$, under the GRH for the classical Dirichlet $L$-functions $L(s, \chi)$.

More recently, in \cite{Wa2026}, the third author studied lower bounds for primes with prescribed Frobenius fields for certain non-CM elliptic curves $E$ over $\Q$. 
The argument builds on ideas of Elkies and refined arithmetic properties of singular moduli.

In contrast to these results, our approach uses methods from arithmetic geometry to study homomorphisms between elliptic curves and is closer in spirit to the method of Charles. Our result applies to arbitrary pairs of elliptic curves over number fields, with or without complex multiplication.

As a consequence of Theorem
\ref{theorem:main-theorem}, we obtain the following
lower bound for primes at which the geometric
endomorphism algebra contains a prescribed
imaginary quadratic field, a problem considered in \cite{Wa2026}.
\begin{corollary}\label{cor:Frob-field}
Let $E/K$ be a non-CM elliptic curve, 
$L$ be any fixed imaginary quadratic field.
Then, for every $0<\eta<1/2$, we have
\[
\#\left\{
v\in \Sigma_{K}:
\Norm v\le x, v\nmid N_E,
L\hookrightarrow
\End_{\overline{\mathbb F}_v}(E_{v, 0})
\otimes_{\mathbb Z}\mathbb Q
\right\}
\gg_{E,K,L,\eta}(\log\log x)^\eta
\]
for all sufficiently large $x$.
\end{corollary}
\begin{proof}
Let $H$ be the Hilbert class field of $L.$  By CM theory,  we can choose $E'/H$ to be a CM elliptic curve with CM by $L$.  Applying \Cref{theorem:main-theorem} to $E$ and $E'$ over $HK$ gives 
  \[
  \#\left\{
v\in \Sigma^{\operatorname{good}}_{HK}:
\Norm v\le x, v\nmid N_EN_{E'},
E_{v, 0}\sim E'_{v, 0}
\right\}\gg_{E,K,L,\eta}(\log\log x)^\eta.
  \]
   On the other hand, for all primes $v$ counted above, since $E_{v, 0}\sim E'_{v, 0}$, we have $\End_{\overline{\mathbb F}_v}(E'_{v, 0})
\otimes_{\mathbb Z}\mathbb Q\simeq \End_{\overline{\mathbb F}_v}(E_{v, 0})
\otimes_{\mathbb Z}\mathbb Q$. Hence,
  \[
  L\hookrightarrow \End(E')\otimes \Q\hookrightarrow \End_{\overline{\mathbb F}_v}(E_{v, 0})
\otimes_{\mathbb Z}\mathbb Q.
\]
Therefore, the desired lower bound follows since 
\begin{align*}
  \#\left\{
v\in \Sigma^{\operatorname{good}}_{HK}:
\Norm v\le x, v\nmid N_EN_{E'},
E_{v, 0}\sim E'_{v, 0}
\right\} & \ll_{E, K, L} \\
 & \hspace{-5cm} \#\left\{
v\in \Sigma_{K}:
\Norm v\le x, v\nmid N_E,
L\hookrightarrow
\End_{\overline{\mathbb F}_v}(E_{v, 0})
\otimes_{\mathbb Z}\mathbb Q
\right\}.
\end{align*}
\end{proof}

The set $\mathcal S_{E,E'}$ also has a geometric interpretation. For a smooth projective variety $X$ over an algebraically closed field, let $\operatorname{NS}(X)$ be the N\'eron--Severi group of $X$ and write $\rho(X)=\operatorname{rank}_{\mathbb Z}\operatorname{NS}(X)$. The N\'eron--Severi group of a product of elliptic curves $E \times E'$ is isomorphic to $\mathbb Z^2\oplus\operatorname{Hom}(E,E')$, where the two copies of $\mathbb Z$ are generated by the divisor classes of $E\times\{0_{E'}\}$ and $\{0_E\}\times E'$, and $\operatorname{Hom}(E,E')$ is the set of geometric isogenies from $E$ to $E'$; see \cite[Proposition~2.3]{RosenShnidman2014}.
If $E$ and $E'$ are not isogenous over $\overline{K}$, then $\rho(E\times E')=2$. 
On the other hand,
\[
\rho(E_{v,0}\times E'_{v,0}) =2+\operatorname{rank}_{\mathbb Z}\operatorname{Hom}(E_{v,0},E'_{v,0}),
\]
where $E_{v, 0}$ and $E'_{v, 0}$ are the reductions of $E$ and $E'$ modulo the residue field at $v$, and $\operatorname{Hom}(E_{v,0},E'_{v,0})$ is the set of geometric isogenies from $E_{v,0}$ to $E'_{v,0}$ (see the beginning of Section \ref{sec:isogeny-lattices} for more details on the notation).  
Consequently, $\mathcal S_{E,E'}$ consists exactly of the
common good places at which the Picard number of the
geometric special fiber is larger than that of the
geometric generic fiber. The additional divisor classes arise from graphs of homomorphisms between the reductions. As explained in \cite[\S1]{Charles}, this is an arithmetic analogue of the Noether--Lefschetz phenomenon. Our result gives a quantitative
lower bound for the number of these places.

As an application of Theorem~\ref{theorem:main-theorem}, we also give a lower bound for the number of places where the Picard rank jumps for the associated Kummer surfaces.

\begin{corollary}
Let $E,E'$ be elliptic curves over $K$ that are not isogenous over $\overline{K}$, and let $X=\operatorname{Kum}(E\times E')$ be the associated Kummer surface. For $v\in\Sigma_K^{\rm good}$ with $v\nmid2$, write $X_{v,0}=\operatorname{Kum}(E_{v,0}\times E'_{v,0})$ for its geometric special fiber. For every $0<\eta<1/2$, we have
\[
\#\{v\in\Sigma_K^{\rm good}: v\nmid2,\ \Norm v \le x,\ \rho(X_{v,0})>18\} \gg_{E,E',K,\eta}(\log\log x)^\eta
\]
for all sufficiently large $x$.
\end{corollary}

\begin{proof}
For an abelian surface $A$ over an algebraically closed field of characteristic different from $2$, the Kummer formula gives $\rho(\operatorname{Kum}(A))=16+\rho(A)$; see \cite{Shioda1979}. The preceding description of the N\'eron--Severi group therefore gives $\rho(X_{\overline K})=18$ and $\rho(X_{v,0})>18$ if and only if $v\in\mathcal S_{E,E'}$. The assertion follows from Theorem~\ref{theorem:main-theorem}. \end{proof}

\subsection{Strategy of the proof}

Isogenies of degree $N$ are understood  via the {\it Hecke correspondence}.  
Let  $e_N := N \prod_{p \mid N} \left( 1+ \frac{1}{p} \right)$, and let $E$ be an elliptic curve over a field $F$ of characteristic 0. 
Then, there are exactly $e_N$ elliptic curves $E_{1}, \dots, E_{e_N}$ over $\overline{F}$ such that $E$ is isogenous to $E_i$ with a cyclic isogeny of degree $N$. The curves $E_1, \dots, E_{e_N}$ are called the {\it Hecke translates of $E$}. \\

Let $E, E'$ be non-isogenous elliptic curves over a number field $K$.
For each place $v \in \Sigma_K^{\rm good}$, let $I_v(N)$
be the local arithmetic intersection number of $E'$  with the $e_N$ Hecke translates $E_i$. Clearly, every place $v \in \Sigma_K^{\rm good}$ such that $I_v(N) \neq 0$ necessarily belongs to
$\mathcal{S}_{E,E',N}$.
The height identity expresses the arithmetic
intersection number of the $e_N$ Hecke translates of $E$ with $E'$ as a sum
of local intersection numbers at all places, leading to the identity
\begin{align}\label{autissier}
\sum_{v \in \Sigma_K} I_v(N) + G_\infty(N) = 6 d_K e_N \log{N} + O_{E, E', K}(e_N\log \log N)
\end{align}
of Proposition \ref{ecadd:height}, where $G_\infty(N)$ is the sum of the local intersection numbers at Archimedean places.

The identity \eqref{autissier} provides the natural lower bound 
\begin{align} \label{lower-bound}
\sum_{v \in \Sigma_K} I_v(N) + G_\infty(N) \gg_{K, E, E'} e_N \log N.
\end{align}
Our goal is to obtain an upper bound for the left-hand side
that can be compared with this lower bound.
For each finite place $v$, the Gross--Zagier formula gives
\begin{align} \label{from-GZ}
I_v(N) \leq 12 \log q_v
\sum_{n\geq 0} |A_{v,n}(N)|,
\qquad
|A_{v,n}(N)| \leq e_N,
\end{align}
as explained in Section \ref{sec:Weighted local contributions}.
Here $A_{v,n}(N)$, defined in \eqref{eq:AvnN},
denotes the set of relevant cyclic $N$-isogenies between
$E_{v, 0}$ and $E'_{v, 0}$.
If there exists such an isogeny between $E_{v, 0}$ and $E'_{v, 0}$, we define the \textit{isogeny lifting level} of $E$ and
$E'$ at $v$ to be the largest integer $n$ for which
$A_{v,n}(N)$ is nonempty. 

Thus, obtaining an upper bound for the left-hand side
of \eqref{lower-bound} amounts to addressing the following three tasks:
\begin{enumerate}
    \item to bound the size of the places $v$  such that  $I_v(N) \neq 0$;
\item   to bound the local intersection numbers $I_v(N)$  by controlling the isogeny lifting level and the cardinalities  $|A_{v,n}(N)|$ in \eqref{from-GZ};
\item to bound the contributions to the sum 
over the places $v\in  \mathcal{S}_{0}$, and from the Archimedean places.
\end{enumerate}

A crucial ingredient in our argument is to consider many degrees
$N\in[Y/2,Y]$ simultaneously. By summing the corresponding intersection
numbers over a suitable family of such degrees, we obtain a stronger
lower bound than would be possible from a single Hecke correspondence.

We make our strategy more precise below.

\begin{enumerate}
\item
    At ordinary places, we reduce the problem of counting cyclic isogenies of degree $N$ from $E$ to $E'$ to that of counting representations of $N$ by suitable quadratic forms, and we use a uniform upper bound for the number
    of integers represented by a positive definite binary quadratic
    form (\Cref{ecadd:binary}) to show that, for any fixed ordinary
    prime, the set of degrees $N\in[Y/2,Y]$ for which the prime
    contributes is negligible (\Cref{ecadd:ordinary}).

    At supersingular places $v$ where $\Norm v$ is sufficiently large relative to $Y$, 
    by combining properties of the Gram matrices associated with lattices of isogenies of supersingular elliptic curves
    with techniques from the geometry of numbers, we
     show that the number of
    degrees $N\in[Y/2,Y]$ for which $v$ contributes to $I_v(N)$ is negligible
    (\Cref{ecadd:large-support}). 
    
    The most involved case concerns supersingular places where $\Norm v$ is small relative to $Y$.
    Using CM lifting
    techniques as in \cite[Proposition~5.15]{Charles}, we prove
    that the set of degrees $N$ admitting a contribution to $I_{v}(N)$ from a
    supersingular place with isogeny level $h_v(Y)$ is also negligible (\Cref{ecadd:ss-deep}).
    \item
    In view of the preceding estimates, it remains to bound $|A_{v, n}(N)|$ for $n\leq h_v(Y)$ at supersingular places.
 By studying the simultaneous lifting locus of three independent
    homomorphisms and applying the length formula of Kudla--Rapoport
    \cite[Proposition~6.2]{KudlaRapoportAHZ}, we obtain an upper bound
    for the common lifting level in terms of the discriminant of a
    rank-two local Hom-lattice (\Cref{ecadd:ss-ternary}).
    This allows us to show that, for all but a negligible set of
    degrees $N\in[Y/2,Y]$, we have $|A_{v, a_v(Y)}(N)|\leq \varepsilon e_N$ for some $a_v(Y)<h_v(Y)$
    (\Cref{ecadd:ss-shallow}).

    \item
    Finally, using the effective CM lifting results of
    \cite[Proposition~5.22]{Charles}, together with the estimates
    of \Cref{ecadd:fixed-good,ecadd:arch}, we show that, for all
    but a small set of degrees $N\in[Y/2,Y]$, the contributions from $v\in \cS_0$ 
    and from the archimedean
    terms are negligible compared with the main term in the
    arithmetic intersection formula.
\end{enumerate} 

Combining the estimates from (1)--(3) above for all but a negligible set of degrees  $N\in [Y/2, Y]$, we get an upper bound of the global intersection number. Comparing with the height identity forces the intersections to be supported at many distinct places.  A modular polynomial height estimate (\Cref{bounding-p-with-N}) then bounds
the norms of these places in terms of $Y$ and gives the stated lower bound.

A key property of many of our local estimates is that they are independent of the place $v$. In the work of \cite{Charles}, the author assumes  that only a finite number of places $v \in \Sigma_K$ are such that $I_v(N) \neq 0$ to get a contradiction from \eqref{autissier}. Hence, the uniformity   in $v$ is not required. Another difficulty in the proof lies in controlling the lifting levels of isogenies in terms of their degrees. This requires a combination of nontrivial applications of arithmetic intersection theory, Grothendieck--Messing deformation theory, and several analytic number-theoretic inputs, together with a careful choice of the exceptional degrees $N$ to be excluded from each dyadic interval. Moreover, the $\log\log$-type lower bound in \Cref{theorem:main-theorem} is essentially optimal within the framework of the present method, unless substantial improvements to \Cref{ecadd:ss-shallow} and \Cref{ecadd:support-height} can be achieved.

\subsection{Overview of the paper}

Section~\ref{sec:simple-stuff}  introduces the notation and recalls the necessary facts about Hecke correspondences and height estimates. Section~\ref{sec:isogeny-lattices} investigates the structure of filtered Hom lattices between elliptic curves over Artinian rings and establishes counting estimates using both analytic and geometric methods. Section~\ref{sec:cm-approximation} develops two key CM approximation results. %
The proofs rely on CM approximation estimates that are uniform in the isogeny degree. Finally, Section~\ref{sec:global-bound} combines these estimates with the height identity to prove the main theorem.

We use $E,E'$ for a general pair of elliptic curves and $E_y,E_z$ when their $j$-invariants $y,z$ have been fixed. When using the $\ll$-notation, we always indicate the dependence on the various parameters, as in $\ll_{E, E', K}$. Then, $\ll$ means that the implied constant does not depend on any parameter.

\subsection{Disclosure of the use of AI}
During the preparation of this manuscript,  GPT 6 Sol and 6.1 Sol were used to check the rigor of the initial draft, helping us spot imprecise statements and in particular an error in the original proof of Theorem 5.7 and assisting in its subsequent revision. All final arguments and proofs were thoroughly verified by the authors.

\subsection*{Acknowledgment}
We thank Tonghai Yang for drawing our attention to the work of Kudla and Rapoport, which inspired our three-vector argument. We also thank Yingkun Li for helpful discussions. Yu Fu and Tian Wang thank the Max Planck Institute for Mathematics in Bonn for its hospitality and for providing an excellent environment for this work.

\section{Background and Notation} \label{sec:simple-stuff}

\subsection{Places, valuations and absolute values}\label{sec:places}

Let $d_K=[K:\mathbb Q]$. For a finite place $v$ of $K$, let $k_v$ be its residue field, let $\ell_v=\operatorname{char}k_v$, and let $e_v$ and $f_v$ be its ramification index and residue degree. Thus $q_v=\Norm v=\ell_v^{f_v}$ and $e_vf_v\le d_K$. We normalize the valuation by $v(\ell_v)=1$ and the associated absolute value by $|\ell_v|_v=\ell_v^{-1}$.

Let $C_v$ be the completion of the maximal unramified extension of $K_v$, and let $W_v$ be its ring of integers. The residue field of $W_v$ is $\overline{k}_v$. Choose a uniformizer $\varpi_v$ of $W_v$. Then $\ell_v=u_v\varpi_v^{e_v}$ for a unit $u_v\in W_v^\times$, and $\operatorname{ord}_{\varpi_v}(\ell_v)=e_v$.

We write $h$ for the absolute logarithmic Weil height. For a polynomial with integral coefficients, $h$ denotes the logarithm of the largest absolute value of its coefficients.

\subsection{Modular polynomials}

\begin{definition}

For $N\ge1$, let $\Phi_N(X,Y)\in\mathbb Z[X,Y]$ be the classical modular polynomial for cyclic isogenies of degree $N$, with $\Phi_1(X,Y)=X-Y$. Its degree in each variable is
\[
e_N=N\prod_{p\mid N}\left(1+\frac1p\right).
\]

\end{definition}

We will often use the bound
\begin{equation}\label{bound-eN}
e_N\ll N\log\log(3N).
\end{equation}
The modular-polynomial height bound of \cite[Theorem~1.1]{BrPa2024} gives $$h(\Phi_N)\ll e_N\log(2N).$$ 
Therefore, for fixed $y,z\in K$, polynomial evaluation gives
\begin{equation}\label{ineq:heightbd}
h(\Phi_N(y,z))\le h(\Phi_N)+e_N\bigl(h(y)+h(z)\bigr)+2\log(e_N+1)\ll_{y,z}e_N\log(2N).
\end{equation}

\begin{lemma}\label{bounding-p-with-N}

Let $E_y,E_z/K$ be elliptic curves which are not geometrically isogenous. If $v\in\mathcal S_{E_y,E_z,N}$, then
\[
\log \Norm v\ll_{E_y,E_z,K}N\log(2N)\log\log(3N).
\]

\end{lemma}

\begin{proof}

If $\ell_v\mid N$, then $\log q_v=f_v\log\ell_v\le d_K\log N$. Suppose that $(N,\ell_v)=1$. Over $\overline{k}_v$, a degree-$N$ isogeny factors as multiplication by an integer $a$, followed by a cyclic isogeny of degree $M=N/a^2$. Indeed, the elementary divisors of its kernel are $a,ab$, with $a^2b=N$, so the kernel contains $E_{y,v,0}[a]$ and the remaining quotient has cyclic kernel of order $b=M$. Consequently, $\Phi_M(y,z)$ vanishes modulo $v$, and 
$\operatorname{ord}_{\varpi_v}(\Phi_M(y,z)) \geq 1$.
By hypothesis, $\Phi_M(y,z)\ne0$, and the product formula gives
\[
\log q_v\le\operatorname{ord}_{\varpi_v}(\Phi_M(y,z))\log q_v\le d_Kh(\Phi_M(y,z)).
\]
The result follows from  \eqref{bound-eN}, \eqref{ineq:heightbd},  and $M\le N$.

\end{proof}

\subsection{Hecke correspondences}\label{sec:2.3}

Let $X(1)$ be the compactified coarse modular curve over $\mathbb Z$. The modular $j$-function identifies $X(1)$ with $\mathbb P^1_{\mathbb Z}$, and its complement of the cusp with $\mathbb A^1_{\mathbb Z}$.

For a positive integer $N$, we denote by $t_N \subseteq X(1) \times_{\Z} X(1)$ the {\it Hecke correspondence of order $N$}, induced by the two maps from $X_0(N)$ to $X(1)$. The Hecke correspondence has bidegree $(e_N,e_N)$.

Let $y \in \C$, which we consider as a point on $X(1)(\C)$. We write the {\it Hecke orbit} of $y$, denoted $t_{N^*} y$, as the divisor
\begin{align} \label{def-HC}
t_{N^*} y = \alpha_1 + \dots + \alpha_{e_N}
\end{align}
where $\alpha_i = j(\tau_i)$, $\tau_i \in \mathbb{H}$ for $1 \leq i \leq e_N$. We also write $\alpha \in |t_{N^*} y|$ to mean that $\alpha$ is one of the $\alpha_i$ in \eqref{def-HC}.

Let $E_y$ and $\{E_i\}_{i=1, \dots, e_N}$ be elliptic curves with $j$-invariant $y$ and $\{\alpha_i\}_{i=1, \dots, e_N}$ respectively. Then, by construction, $$E_y \sim_N E_i, 
\quad 1 \leq i \leq e_N,$$
and the curves $E_i$ are the only curves over $\C$ which are isogenous to $E_y$ with a cyclic isogeny of degree $N$.

\subsection{Lattice point counting}

We gather here the relevant definitions and results that we will need on lattices. The material of this section is adapted from \cite{EsKa1995}.

Let $\Lambda$ be a lattice of rank $r$ in $\mathbb R^n$, with the Euclidean inner product $\langle\ ,\ \rangle$. Its determinant $d(\Lambda)$, also denoted $\operatorname{covol}(\Lambda)$, is the $r$-dimensional volume of a fundamental parallelepiped in its real span. For an integral basis $u_1,\ldots,u_r$, let $G=(\langle u_i,u_j\rangle)_{1\le i,j\le r}$. We define
\[
\disc(\Lambda):=\det G=d(\Lambda)^2=\operatorname{covol}(\Lambda)^2.
\]

A basis $L_1,\ldots,L_r$ is reduced if it minimizes $\prod_{i=1}^r\|L_i\|$ among integral bases. Minkowski's theorem gives a constant $\gamma_r>0$, depending only on $r$, such that
\begin{equation}\label{bound-disc0}
\prod_{i=1}^r\|L_i\|\ge\disc(\Lambda)^{1/2}\ge\gamma_r\prod_{i=1}^r\|L_i\|.
\end{equation}

If $\Lambda'\subseteq\Lambda$ has full rank, then
\[
\disc(\Lambda')=[\Lambda:\Lambda']^2\disc(\Lambda),\qquad
\operatorname{covol}(\Lambda')=[\Lambda:\Lambda']\operatorname{covol}(\Lambda).
\]

\begin{definition}
Let $B(x)$ be the ball of radius $x>0$ centered at the origin in $\mathbb{R}^n$. The successive minima of an $r$-dimensional lattice $\Lambda$ are defined as follows: for $1\leq k\leq r$, $\mu_k=\mu_k(\Lambda)$ is the infimum over all positive numbers $x$ such that the set $B(x)\cap \Lambda$ contains $k$ linearly independent elements.

\end{definition}

In relation to reduced basis, we have
\begin{equation} \label{reduced-basis}
|L_1|=\mu_1, \;
|L_j|\ll \mu_j\leq |L_j|, \;
2 \leq j \leq r,
\end{equation}
where the implied constants depend only on $j$, and not on the lattice $\Lambda$. Using \eqref{reduced-basis} and \eqref{bound-disc0}, we have
\begin{equation} \label{bound-disc}
|\mu_1|\cdots |\mu_r|\ll \disc(\Lambda)^{1/2} \ll  |\mu_1|\cdots |\mu_r|,
\end{equation}
for some constants that depend only on $r$, and not on the lattice $\Lambda$.

In this paper, we are interested in lattices with a {\it positive definite quadratic form}. A quadratic form $Q$ on a lattice $L$ is a function $Q: L \rightarrow \R$ such that $Q(s)=Q(-s)$ for all $s \in L$, and such that the pairing
\begin{align*}
L \times L &\rightarrow \R, \\
(s,t) &\mapsto Q(s+t) - Q(s) - Q(t)
\end{align*}
is bilinear. A quadratic form is positive definite if $Q(s) \geq 0$ for $s \in L$ and $Q(s)=0 \iff s=0$.

For such a form, we use the inner product $$\langle s,t\rangle=\tfrac12(Q(s+t)-Q(s)-Q(t))$$ and the norm $\sqrt{Q(s)}$.

\begin{lemma}[Lemma 4.2.1, \cite{ShTa2020}]
\label{count-lattice-points} Let $L$ be an $r$-dimensional lattice with a positive definite quadratic form $Q$. Let $\mu_1\leq \mu_2\leq \ldots\leq \mu_r$ denote the successive minima of $L$.  Then
\[
\#\{s\in L: Q(s)\leq N\}=O\Big(\sum_{0\leq j\leq r}\frac{N^{j/2}}{\mu_1\ldots \mu_j}\Big),
\]
where the implied constant depends only on $r$.

\end{lemma}

\section{Local isogeny lattices of elliptic curves}\label{sec:isogeny-lattices}

Let $v\in\Sigma_K$ be a finite place. We use the local field $C_v$, its ring of integers $W_v$, and the notation $e_v,f_v,\ell_v,q_v,\varpi_v$ from Section~\ref{sec:simple-stuff}.

For $n\ge0$, let $$W_{v,n}=W_v/\varpi_v^{n+1}W_v.$$ In particular, $W_{v,0}=\overline{k}_v$.

\begin{definition}

1) For any elliptic curve $E_v/W_v$ and any $n \geq 0$, let $E_{v,n}$ denote the reduction of $E_v$ over $W_{v,n}$. In particular, $E_{v, 0}$ is an elliptic curve over $\overline{k}_v$.\\

2) For any elliptic curves $E_v, E'_v/W_v$, let
\begin{align*}
H_{v,n} &= H_{v,n}(E_{v}, E'_{v}) := \operatorname{Hom}(E_{v,n}, E'_{v,n}).
\end{align*}

\end{definition}

Restriction identifies
\[
H_{v,n+1}\subseteq H_{v,n}\subseteq H_{v,0},
\]
and
\[
\bigcap_{n\ge0}H_{v,n}
=
\operatorname{Hom}(E_v,E_v').
\]
We remark that the degree of a homomorphism is preserved by base change. 

In this section, we prove various arithmetic and algebraic properties of $H_{v, n}$. 

At level zero, $H_{v,0}=\operatorname{Hom}_{\overline{k}_v}(E_{v,0},E'_{v,0})$. It is a lattice of rank $0$ if the two curves are not isogenous over $\overline{k}_v$, of rank $2$ if they are ordinary and isogenous over $\overline{k}_v$, and of four if they are both supersingular (and then necessarily isogenous over $\overline{k}_v$).
Indeed, given an isogeny $f:E_{v,0}\to E'_{v,0}$ over $\overline{k}_v$, the map $\phi\mapsto\widehat f\circ\phi$ embeds $H_{v,0}$ into $\operatorname{End}_{\overline{k}_v}(E_{v,0})$. Its image contains $(\deg f)\operatorname{End}_{\overline{k}_v}(E_{v,0})$ since $\widehat f\circ f=[\deg f]$. Thus the two lattices have the same rank. For an ordinary elliptic curve over $\overline{k}_v$, the endomorphism ring is an order in an imaginary quadratic field. For two supersingular elliptic curves, the rank-four assertion is \cite[Lemma~42.1.11]{Voight}. Furthermore, by Lemma~\ref{lem:successive-minima-lifting}, $H_{v,n}$ has the same rank as $H_{v,0}$ for every $n\ge0$.

We equip these Hom lattices with the degree form and its associated norm:
\begin{align*}
Q(\phi) := \deg\phi, \qquad \|\phi\|:=\sqrt{\deg\phi}.
\end{align*} For $N, X\ge1$, let
\[
H_{v,n}(N)=\{\phi\in H_{v,n}:Q(\phi)=N\},\qquad
H_{v,n}(\le X)=\{\phi\in H_{v,n}:Q(\phi)\le X\}.
\]

\begin{definition}

When $H_{v,0}\ne0$, let $\mu_{n,i}$, $1\le i\le r:=\operatorname{rank}(H_{v,n})$, be the successive minima of $H_{v,n}$.

\end{definition}

\subsection{The filtration at a fixed good place}

We first recall the following result from \cite{ShTa2020}.

\begin{lemma}[Lifting Lemma from \cite{ShTa2020}]

\label{lem:injective-Hom-lifting} Let $e_v$ be the local ramification index at $v$. For every \(n\ge 2e_v -1\),
\(\ell_vH_{v,n}\subseteq H_{v,n+e_v},\)
and multiplication by \(\ell_v\) induces an injective homomorphism
\[
[\ell_v]:
\frac{H_{v,n}}{H_{v,n+e_v}}
\hookrightarrow
\frac{H_{v,n+e_v}}{H_{v,n+2e_v}}.
\]

\end{lemma}

\begin{proof}

The Grothendieck--Messing argument in the proof of \cite[Lemma~4.1.2]{ShTa2020} applies to the three quotients of $W_v$ by $\varpi_v^{n+1}$, $\varpi_v^{n+1+e_v}$ and $\varpi_v^{n+1+2e_v}$. Let $R'=W_{v, n+2e_v}$, $R=W_{v, n}$ and $I:=\ker(R'\to R)$. Then, for $n\ge 2e_v-1$, we have $I^2=0$ and has the required nilpotent divided powers.   
Multiplication by $\ell_v=u_v\varpi_v^{e_v}$ gives the asserted inclusion \cite[Lemma~4.1.2 (i)]{ShTa2020}  and injectivity \cite[Lemma~4.1.2 (ii)]{ShTa2020}.

\end{proof}

The next lemma concerns lifting by one $\varpi_v$-adic level. The kernel of $W_{v,n+1}\to W_{v,n}$ is $\varpi_v^{n+1}W_v/\varpi_v^{n+2}W_v$, which is square-zero and annihilated by $\ell_v$ for every $n\ge0$. Thus multiplication by $\ell_v$ kills the differences between local lifts and their failure to preserve addition, giving a homomorphism lifting $\ell_v\alpha$. The proof is standard and we include the details for completeness.

\begin{lemma}\label{lem:successive-minima-lifting}

For every $n\ge0$, we have $\ell_vH_{v,n}\subseteq H_{v,n+1}$. Consequently,
\[
\ell_v^nH_{v,0}\subseteq H_{v,n}\subseteq H_{v,0}.
\]
Thus every $H_{v,n}$ has the same rank as $H_{v,0}$, and $H_{v,0}/H_{v,n}$ is a finite group of $\ell_v$-power order.

\end{lemma}

\begin{proof}
 Let $R'=W_{v,n+1}$, $R=W_{v,n}$ and $I=\ker(R'\to R)$. 
 Let 
\[
I:=\ker(R'\to R)=\varpi_v^{n+1}W_v/\varpi_v^{n+2}W_v.
\]
Since $n\ge0$ and $e_v\ge1$, we have $I^2=0$ and $\ell_v I=0$. Let $\alpha:E_{v,n}\to E'_{v,n}$ be a homomorphism. By smoothness of $E'_{v,n+1}$ over $W_{v,n+1}$, there is an affine open cover $\{U_i\}$ of $E_{v,n+1}$ and morphisms $f_i:U_i\to E'_{v,n+1}$ whose reductions to $W_{v,n}$ agree with the restrictions of $\alpha$.

Choose a formal parameter $T$ along the zero section of $E'_{v,n+1}$. Multiplication by $\ell_v$ has the formal expansion
\[
[\ell_v]^*T=\ell_v T+\sum_{j\ge2}c_jT^j, \qquad c_j\in R'.
\]
On an affine open subscheme $U=\operatorname{Spec}A$ of $U_i\cap U_j$, where  
$A$ is the ring of regular functions on $U$, 
let $d=f_i|_U-f_j|_U$, using the group law on the target. The reduction of $d$ is the zero map. Hence $t=d^*T$ belongs to $IA$. Since $(IA)^2=0$ and $\ell_v IA=0$, we obtain
\[
([\ell_v]\circ d)^*T =\ell_v t+\sum_{j\ge2}c_jt^j=0.
\]
Thus $[\ell_v]\circ d$ is the zero map, and $[\ell_v]\circ f_i=[\ell_v]\circ f_j$ on every overlap. These morphisms therefore glue to a morphism
\[
g:E_{v,n+1}\longrightarrow E'_{v,n+1}
\]
whose reduction to $R$ is $\ell_v\alpha$.

It remains to check that $g$ preserves addition. Let $m:E_{v,n+1}\times_{R'}E_{v,n+1}\to E_{v,n+1}$ be the addition map, and let $\operatorname{pr}_1$ and $\operatorname{pr}_2$ be the two projections.
On each open set $(U_i\times_{R'}U_j)\cap m^{-1}(U_k)$, the morphism
\[
f_k\circ m-f_i\circ\operatorname{pr}_1 -f_j\circ\operatorname{pr}_2
\]
reduces to zero because $\alpha$ is a homomorphism. Applying the preceding formal group calculation on affine opens shows that multiplication by $\ell_v$ kills this morphism. Since these open sets cover $E_{v,n+1}\times_{R'}E_{v,n+1}$, we obtain
\[
g\circ m =g\circ\operatorname{pr}_1+g\circ\operatorname{pr}_2.
\]
Thus $g$ is a homomorphism lifting $\ell_v\alpha$, and $\ell_v H_{v,n}\subseteq H_{v,n+1}$.
Iteration gives
\[
\ell_v^nH_{v,0}\subseteq H_{v,n}\subseteq H_{v,0}.
\]
The quotient $H_{v,0}/H_{v,n}$ is a quotient of $H_{v,0}/\ell_v^nH_{v,0}$, so it is finite and has $\ell_v$-power order. In particular, $H_{v,n}$ has the same rank as $H_{v,0}$.

\end{proof}

We note that Lemma~\ref{lem:injective-Hom-lifting} cannot be derived directly form the proof of Lemma~\ref{lem:successive-minima-lifting}. The former also contains a division assertion: if $\alpha\in H_{v,n}$ and $\ell_v\alpha\in H_{v,n+2e_v}$, then $\alpha\in H_{v,n+e_v}$. The local gluing argument in the proof of Lemma~\ref{lem:successive-minima-lifting} does not give this implication. Indeed, the differences between local lifts may be nonzero even when multiplication by $\ell_v$ kills them, so agreement after multiplication does not imply agreement of the original local lifts.
Instead we use Grothendieck--Messing theory to compare the lifting conditions over $W_{v,n}$, $W_{v,n+e_v}$ and $W_{v,n+2e_v}$. The condition $n\ge2e_v-1$ ensures that the kernel of $W_{v,n+2e_v}\to W_{v,n}$ is square-zero and that its canonical divided powers are nilpotent. Lifting is then equivalent to preservation of the Hodge filtrations. The resulting calculation in free modules then recovers the lifting condition for $\alpha$ at level $n+e_v$ from that for $\ell_v\alpha$ at level $n+2e_v$.



\begin{lem}\label{ecadd:fixed-rank}
Let $v$ be a place at which $E_v$ and $E'_v$ have good reduction, let $\ell=\ell_v$, and
let $$\Lambda_v^\infty =\bigcap_{n\ge0}(H_{v,n}\otimes\mathbb Z_\ell),$$ where the intersection is taken in $H_{v,0}\otimes\mathbb Z_\ell$. Then $\operatorname{rank}_{\mathbb Z_\ell}\Lambda_v^\infty\le2$.

\end{lem}

\begin{proof}

Let $A=E_{v}\times E'_{v}$, with its product principal polarization. The Serre--Tate argument in the proof of \cite[Lemma~4.1.3]{ShTa2020} gives an injection from $\Lambda_v^\infty$ into $\operatorname{Hom}_{W_v} (E_{v}[\ell^\infty],E'_{v}[\ell^\infty])$. For $\phi\in\Lambda_v^\infty$, let $s_\phi=\bigl(\begin{smallmatrix} 0&\phi^\dagger\\ \phi&0 \end{smallmatrix}\bigr)$, where $\phi^\dagger$ is the adjoint under the principal polarizations. This is a self-adjoint endomorphism of $A[\ell^\infty]$. The two projections $e_y,e_z$ onto the factors are also self-adjoint, and their span intersects the space of the $s_\phi$ trivially.

Let $K_0=W(\overline{k}_v)[1/\ell]$, and let $D=H^2_{\mathrm{cris}}(A_0/W(\overline{k}_v))[1/\ell](1)$, where $A_0$ is the special fiber of $A$. Write $D_{C_v}=D\otimes_{K_0}C_v$. Under the identification given by the product polarization, the endomorphisms $e_y,e_z,s_\phi$ determine Frobenius-fixed classes in $D$. Since these endomorphisms lift over $W_v$, they preserve the Hodge filtration on the de Rham realization of $H^1$. Their classes therefore belong to $\mathrm{Fil}^0D_{C_v}$.

Let $M\subseteq D$ be the $K_0$-span of these classes. Frobenius-fixed vectors that are linearly independent over $\mathbb Q_\ell$ remain linearly independent over $K_0$. Thus $\dim_{K_0}M =2+\operatorname{rank}_{\mathbb Z_\ell}\Lambda_v^\infty$. Moreover, $M$ has a Frobenius-fixed basis, so its Newton number is $t_N(M)=0$, and $M\otimes_{K_0}C_v\subseteq\mathrm{Fil}^0D_{C_v}$.

We apply the weak-admissibility argument in the proof of \cite[Lemma~4.3.2]{ShTa2020}. The filtered isocrystal of $A$ is weakly admissible, and this property is preserved by the completed unramified base change from $K_v$ to $C_v$. Since $A$ is an abelian surface, $\dim_{C_v}\mathrm{Fil}^0D_{C_v}=5$, $\dim_{C_v}\mathrm{Fil}^1D_{C_v}=1$, and $\dim_{C_v}\mathrm{Fil}^2D_{C_v}=0$. Hence $\dim_{K_0}M\le5$. Write $t_H(M)$ and $t_N(M)$ for the Hodge and Newton numbers of $M$, respectively. If equality held, then $M\otimes_{K_0}C_v=\mathrm{Fil}^0D_{C_v}$. The induced filtration would give $t_H(M)=1$, contrary to $t_H(M)\le t_N(M)=0$. Therefore $\dim_{K_0}M\le4$, which proves the assertion.

\end{proof}

\begin{prop}\label{ecadd:fixed-structure}
Let $v$ be a place at which $E_v$ and $E'_v$ have good reduction and such 
that the reductions $E_{v, 0}$ and $E'_{v, 0}$ are isogenous. Let $\ell=\ell_v$, and let $r=\operatorname{rank}H_{v,0}$. The following statements hold:

\begin{enumerate}

\item There are a fixed level $a$ and a saturated submodule $\Lambda_v^\infty\subseteq H_{v,a}\otimes\mathbb Z_\ell$ of rank $r'\le2$, such that
\[
H_{v,a+ke_v}\otimes\mathbb Z_\ell
=\Lambda_v^\infty+\ell^k(H_{v,a}\otimes\mathbb Z_\ell)
\qquad(k\ge0).
\]

\item For any $Y\geq 1$,  the vectors of degree at most $Y$ in $H_{v,n}$ span a rational space of dimension at most two if $n\ge c_v(1+\log Y)$.
\item If $E$ and $E'$ are geometrically nonisogenous, then $r'<r$ and
\[
\operatorname{covol}(H_{v,a+ke_v})
=\ell^{(r-r')k}\operatorname{covol}(H_{v,a}).
\]

\end{enumerate}

\end{prop}

\begin{remark}

The initial level $a$ is not asserted to be effective, i.e., $a$ and the constant $c_v$ depend on the fixed curves and on $v$.

\end{remark}

\begin{proof}

Every $H_{v,n}$ has rank $r\le4$, and its successive quotients have finite $\ell$-power order. Initially let $a=2e_v-1$. By Lemma~\ref{lem:injective-Hom-lifting}, for every $n\ge a$ we have $\ell H_{v,n}\subseteq H_{v,n+e_v}$; moreover, if $\alpha\in H_{v,n}$ and $\ell\alpha\in H_{v,n+2e_v}$, then $\alpha\in H_{v,n+e_v}$. We follow the stabilization argument in the proof of \cite[Theorem~4.1.1]{ShTa2020}. Once the successive quotients stabilize, we will increase $a$ by a multiple of $e_v$, preserving $a\ge2e_v-1$ and $e_v\mid a+1$.

Let $F_k=H_{v,a+ke_v}\otimes\mathbb Z_\ell$. By Lemma~\ref{lem:injective-Hom-lifting}, we have $\ell F_k\subseteq F_{k+1}$. If $x\in F_0$ and $\ell x\in F_{k+1}$, repeated application of the division statement in the same lemma gives $x\in F_k$. Consequently,
\[
F_{k+1}\cap\ell F_0=\ell F_k.
\]
The same lemma shows that multiplication by $\ell$ induces an injection
\[
F_k/F_{k+1}\hookrightarrow F_{k+1}/F_{k+2}.
\]

Let $u_k=\dim_{\mathbb F_\ell}(F_k/F_{k+1})$. Since each $F_k$ has rank $r$ and $\ell F_k\subseteq F_{k+1}$, we have $0\le u_k\le u_{k+1}\le r$. Thus there is an integer $k_0$, depending only on the fixed curves and $v$, such that $u_k=u$ for every $k\ge k_0$. Replacing $a$ by $a+k_0e_v$ and shifting the indices accordingly, we may assume that $\dim_{\mathbb F_\ell}(F_k/F_{k+1})=u$ for every $k\ge0$.

For $k\ge1$, the kernel of $F_k\to F_0/\ell F_0$ is $F_k\cap\ell F_0=\ell F_{k-1}$. Its image therefore has dimension
\[
\dim_{\mathbb F_\ell}(F_k/\ell F_{k-1})=\dim_{\mathbb F_\ell}(F_{k-1}/\ell F_{k-1})-\dim_{\mathbb F_\ell}(F_{k-1}/F_k)=r-u.
\]
These images are nested and have the same dimension, so they are equal. The $F_k$ form a decreasing sequence of closed submodules of the compact $\mathbb Z_\ell$-module $F_0$. Let $V$ be the common image of these nested sets in $F_0/\ell F_0$. Then for each $c\in V$, the sets
\[
\{x\in F_k:x\bmod\ell F_0=c\},\qquad k\ge1,
\]
are nonempty nested closed subsets of the compact module $F_0$. Therefore, $\Lambda_v^\infty=\bigcap_{k\ge0}F_k$ maps onto $V$. The intersection identity also shows that $\Lambda_v^\infty$ is saturated in $F_0$. Take $x\in F_k$ and $\phi\in \Lambda_v^\infty$ with $x\equiv \phi\pmod {\ell F_0}$. Then, $x-\phi\in F_k\cap \ell F_0=\ell F_{k-1}$. Therefore, $x\in \Lambda_v^\infty+\ell F_{k-1}$. Conversely, $\Lambda_v^\infty\subseteq F_k$ and $\ell F_{k-1}\subseteq F_k$. Therefore, $F_k=\Lambda_v^\infty+\ell F_{k-1}$, and hence
\begin{equation}\label{ecadd:fixed-filtration}
H_{v,a+ke_v}\otimes\mathbb Z_\ell
=\Lambda_v^\infty+\ell^k(H_{v,a}\otimes\mathbb Z_\ell),
\qquad k\ge0.
\end{equation}
Since the levels $a+ke_v$ are cofinal, their intersection is the module $\Lambda_v^\infty$ defined in Lemma~\ref{ecadd:fixed-rank}. That lemma gives $\operatorname{rank}_{\mathbb Z_\ell}\Lambda_v^\infty\le2$.

Choose a fixed integral basis of $H_{v,a}$. The exterior product of three vectors of degree at most $Y$ has integral coordinates of size $O_v(Y^{3/2})$ in this basis. If these vectors belong to $H_{v,a+ke_v}$, equation~\eqref{ecadd:fixed-filtration} and $\operatorname{rank}\Lambda_v^\infty\le2$ make every coordinate divisible by $\ell^k$. Three independent such vectors would imply $\ell^k\ll_vY^{3/2}$. For $k>c_v'(1+\log Y)$ this is impossible. All short vectors then lie in one rational space of dimension at most two. Absorbing $a$ and $e_v$ into the constant proves the assertion about the span of the short vectors.

Finally assume geometric nonisogeny. If $r'=\operatorname{rank}_{\mathbb Z_\ell}\Lambda_v^\infty$ were equal to $r$, saturation would give $\Lambda_v^\infty=F_0$. Every integral homomorphism in $H_{v,a}$ would then lift to every order. Serre--Tate full faithfulness and formal algebraization would give a nonzero geometric homomorphism $E_v\to E_v'$, a contradiction. Thus $r'<r$. Since the finite-level indices are $\ell$-powers, equation~\eqref{ecadd:fixed-filtration} gives
\[
\operatorname{covol}(H_{v,a+ke_v})
=\ell^{(r-r')k}\operatorname{covol}(H_{v,a})\gg_v\ell^k.
\]

\end{proof}

\subsection{Ordinary case}

The goal of this section is to prove \Cref{ecadd:ordinary}  by establishing a uniform bound for the number of integers of bounded height represented by binary quadratic forms. In particular, \Cref{ecadd:ordinary} shows that, at a fixed common ordinary prime $v$, we have $H_{v, 0}(N)=0$ for all but a small exceptional set of degrees $N\in[1,Y]$.

If $v$ is an ordinary prime for both $E_v$ and $E_v'$ and $H_{v,0} \neq 0$, then $H_{v, n}$ is a rank 2 lattice for all $n\geq 0$, and $Q$ is a positive-definite {\it binary} quadratic form. We first give a completely explicit upper bound for the number of integers represented by such a form, applying an upper bound sieve. 

Recall that if $Q$ is a primitive binary quadratic form of squarefree discriminant $\Delta<0$, then Bernays' theorem \cite{Bernays1912} asserts that
\[
B_Q(x):=\#\{n\le x: n \text{ is represented by $Q$}\}= C(\Delta)\frac{x}{\sqrt{\log x}}+O\left(\frac{x}{(\log x)^{1/2+\delta}} \right)
\]
where $0<\delta<\min\{1/h(\Delta), 1/4\}$, and  $C(\Delta)>0$ is a constant satisfying $C(\Delta)=|\Delta|^{o(1)}$. An explicit formula for this constant was subsequently obtained in \cite[Theorem 4]{MoreeOsburn2006}. Moreover, using  \cite[Theorems 5--6]{BlomerGranville2006} gives uniform asymptotic bounds for $B_Q(x)$ with explicit dependence on $\Delta$.

For our purposes, however, we require a uniform explicit upper bound that is independent of $v$ and $Q$. The following result provides such a bound.

\begin{lem}\label{ecadd:binary}

There is an effective absolute constant $C$ such that, for every positive-definite binary quadratic form $Q(x, y) \in \Z[x, y]$ and every $X\geq3$,
\[
B_{Q}(X):=\#\{1\leq n\leq X:n\text{ is represented by }Q\}
\leq C\frac{X\log\log(3X)}{\sqrt{\log(3X)}}.
\]
In particular, for every $0<\theta<1/2$, the number of represented integers in $[Y,2Y]$ is $O_\theta(Y/(\log Y)^\theta)$, uniformly in $Q$ and $Y\geq3$, with an effective implied constant.

\end{lem}

\begin{proof}

We first suppose that $Q$ is primitive, and replace $Q$ by its equivalent reduced form if necessary. Write $\Delta<0$ for its discriminant and $D=|\Delta|$. The lattice-point estimate in the ellipse $Q\leq X$ gives \cite[Lemma 3.1]{BlomerGranville2006}
\begin{equation}\label{eq:lattice-point}
B_Q(X)\le \#\{(x,y)\in\mathbb Z^2:Q(x,y)\leq X\}
\ll \frac{X}{\sqrt D}+\sqrt X,
\end{equation}
where the implicit constant in the upper bound is independent of $D$. This proves the assertion with constant $C=C_{\mathrm{prim}}$ when $D\geq\log(3X)$.

Suppose henceforth that $D<\log(3X)$, and let $\chi(n)=(\Delta/n)$ be the Kronecker character modulo $D$. If $\chi(\ell)=-1$ for an odd prime $\ell$, then $\ell\mid n:=Q(x,y)$ implies $\ell$ divides both $x$ and $y$, and $v_\ell(n)$ is even. For $\ell=2$, $\chi(\ell)=-1$ implies   $\Delta\equiv 5\pmod8$. In this case, the reduction of $Q$ at $2$ is $x^2+xy+y^2$, so the same assertion holds. Therefore, we can write $n=m^2a$, where
\[
m=\prod_{\substack{ \chi(\ell)=-1}} \ell^{v_\ell(n)/2}, \qquad a=n/m^2.
\] 
 Therefore,  $Q(x/m, y/m)=a$ with  $a$  coprime to
\(P(z):=\prod_{\substack{\ell< z\\\chi(\ell)=-1}}\ell\)
for any $z>2$.

Let $T\geq1$ and let $z\geq2$ be chosen below. Let
\[
V(z)=\prod_{\ell\mid P(z)}\left(1-\frac1 \ell \right),
\qquad
S(T,z)=\#\{1\leq a\leq T:(a,P(z))=1\}.
\]
Then,
\begin{equation}\label{eq:sieve}
B_Q(X)\leq \sum_{m\leq X^{1/10}}S(X/m^2, z)+\sum_{m>X^{1/10}}\frac{X}{m^2}.
\end{equation}
The second term is bounded above by $O(X^{9/10})$. We now apply the upper bound sieve to estimate $S(T,z)$.

Let
\[
\mathcal{A}:=\{n: 1\leq n\le  T\}, \quad  \mathcal{P}:=\{\ell: \chi(\ell)=-1\}.
\]
Then, for any $d\geq 1$, the set $ \mathcal{A}_d:=\{n\in \mathcal{A}: d\mid n\} $ has cardinality
\[
|\mathcal{A}_d| =\left\lfloor\frac{T}{d} \right\rfloor=\frac{T}{d}+R_d, \quad |R_d|\leq 1.
\]

Let $g$ be the completely multiplicative function with $g(\ell)=1/\ell$ for $\ell\in\mathcal P$ and $g(\ell)=0$ otherwise. Mertens' theorem gives the dimension-one sieve bound
\[
\prod_{w\leq \ell< z} (1-g(\ell))^{-1}\leq K \frac{\log z}{\log w},
\]
where $K\geq 1$ is an absolute constant. By \cite[Section 6.2]{IwKo2004},
\[
S(T,z)=\sum_{n\leq T}\sum_{\substack{d\mid n\\ d\mid P(z)}} \mu(d)=\sum_{d\mid P(z)}\mu(d)|\mathcal{A}_d|.
\]
Then, applying \cite[Corollary 6.2]{IwKo2004} with $y>1$, $\beta=10$, $z= y^{1/10}$, and $s=\log y/\log z=10$, we get
\[
S(T, z)<(1+K^{10}) V(z)T+R(T, z^{10}),
\]
where
\[
R(T,z^{10})\le\sum_{\substack{d<z^{10}\\d\mid P(z)}}|R_d|\le z^{10}.
\]

It remains to give an upper bound for $ V(z)=\prod_{\substack{\ell<z\\ \chi(\ell)=-1}}\left(1-\frac{1}{\ell} \right). $ Let $\sigma=1+1/\log z$. Then
\[
V(z)\leq V_\sigma(z):= \prod_{\substack{\ell<z\\ \chi(\ell)=-1}}\left(1-\frac{1}{\ell^\sigma} \right).
\]
Note that
\begin{align*}
V_\sigma(z)^2  
& =\prod_{\ell<z}\left(1-\frac{1}{\ell^\sigma}\right) \prod_{\ell< z}\left(1-\frac{\chi(\ell)}{\ell^\sigma}\right)^{-1}
\prod_{\substack{\ell< z\\\chi(\ell)=-1}}\left(1-\frac1{\ell^{2\sigma}}\right)
\prod_{\substack{\ell< z\\\ell \mid D}}\left(1-\frac1 {\ell^\sigma}\right)^{-1}.
\end{align*}
The first Euler product in the last expression is $\ll 1/\log z$. Periodicity and the complete character sum formula for non-principal characters imply, by partial summation, that 
\[
0<L(\sigma,\chi)\ll \log(2D).
\]
The elementary prime estimates also give \footnote{In view of the recent proof of GRH for Dirichlet $L$-functions, we have
$|L(\sigma,\chi)|\ll \log\log(2D)$.
However, this refinement does not affect our applications.}
\[
\prod_{\ell< z}\left(1-\frac{\chi(\ell)}{\ell^\sigma}\right)^{-1}
\ll  L(\sigma,\chi)\cdot \prod_{\ell\ge z}\left( 1-\frac{1}{\ell^\sigma}\right)^{-1}\ll \log(2D).
\]
The third Euler product is $\ll 1$ since $\sigma>1$, and the last one is $\ll D/\varphi(D)\ll\log(2D)$. In all, we obtain the bound
\[
V(z)\le V_\sigma(z)\ll \frac{\log(2D)}{\sqrt{\log z}}.
\]
Therefore, we get
\[
S(T, z)\ll \frac{T\log (2D)}{\sqrt{\log z}}+z^{10}.
\]

Choosing $z=(3X)^{1/20}$ and  plugging into \eqref{eq:sieve}, we get
\begin{align*}
B_Q(X) & \ll \sum_{m\leq X^{1/10}}\frac{X\log (2D)}{m^2\sqrt{\log z}}+z^{10} X^{1/10}+X^{9/10}\\
& \leq C_{\mathrm{prim}} \frac{X\log\log (3X)}{\sqrt{\log (3X)}}.
\end{align*}
for a sufficiently large constant $C_{\mathrm{prim}}$ and any $X\geq 3$.

Let $c$ be the greatest common divisor of the coefficients of $Q$, and let $Q_0=Q/c$. Then $B_Q(X)=B_{Q_0}(X/c)$. If $c\le\sqrt X$ and $X\ge9$, the primitive estimate at scale $X/c$ gives the required bound. If $c>\sqrt X$, all represented positive integers are multiples of $c$, so $B_Q(X)\le X/c<\sqrt X$. Increasing the absolute constant covers $3\le X<9$.

\end{proof}

\begin{prop}\label{ecadd:ordinary}

Fix $0<\theta<1/2$. 
Suppose that $E_{v,0}$ and $E'_{v,0}$ are ordinary. Then  
\[
\#\{1\le N\le Y: (\ell_v, N)=1, H_{v, 0}(N)\neq \emptyset\}
\ll_\theta\frac{Y}{(\log(3Y))^\theta}
\qquad(Y\ge3),
\]
where the constant depends only on $\theta$, and then does not depend on $v$.

\end{prop}

\begin{proof}

For $(N,\ell_v)=1$, the modular-polynomial relation gives a geometric cyclic isogeny of degree $N$ between the two reductions. If their Hom group is nonzero, it is a rank-two lattice with the integral positive-definite degree form. Lemma~\ref{ecadd:binary} therefore gives the assertion.

\end{proof}

\subsection{Supersingular case with $\ell>8Y^3$}

The aim of this section is to prove \Cref{ecadd:large-support} by combining properties of the Gram matrices associated with supersingular elliptic curves with techniques from the geometry of numbers. In particular, \Cref{ecadd:large-support} shows that, at a fixed sufficiently large common supersingular prime $v$, we have $H_{v,0}(N)=\emptyset$ for all but a small exceptional set of degrees $N\in[Y/2,Y]$.

Throughout this section, we assume that $v\notin\cS_0$ is a common place of good supersingular reduction and write $\ell=\ell_v$.


\begin{prop}\label{ecadd:ss-incidence}

Suppose that $E_{v,0}$ and $E'_{v,0}$ are supersingular. Then, for $Y\ge3$,
\[
|H_{v,0}(\le Y)|
\lla \frac{Y^2}{\ell}+\frac{Y^{3/2}}{\sqrt{\ell}}+Y+1.
\]

Moreover, for any three $\Z$-linearly independent elements $\phi_1,\phi_2,\phi_3\in H_{v,0}$  we have
\[
\ell
\le \det\bigl(B(\phi_i,\phi_j)\bigr)_{1\le i,j\le3}
\le 8\prod_{i=1}^3Q(\phi_i),
\]
where $B(x,y)=Q(x+y)-Q(x)-Q(y)$ is the integral symmetric bilinear form associated with the degree form $Q$ on $H_{v,0}$.
\end{prop}

\begin{proof}

The lattice $H_{v, 0}$ has rank 4 since $v$ is supersingular. Then, from the lattice estimate in Lemma \ref{count-lattice-points}, we have
\begin{align} \label{from-lemma4.2}
|H_{v,0}(\le Y)|
\ll 1+\frac{Y^{1/2}}{\mu_{0, 1}}+\frac{Y}{\mu_{0,1} \mu_{0,2}}
+\frac{Y^{3/2}}{\mu_{0,1} \mu_{0,2} \mu_{0,3}}+
\frac{Y^2}{\mu_{0,1} \mu_{0,2} \mu_{0,3} \mu_{0,4}},
\end{align}
and it remains to bound the successive minima from below. By \cite[Lemma~42.1.11]{Voight}, there is a prime-to-$\ell$ isogeny $f:E_{v,0}\to E'_{v,0}$. Let $m=\deg f$, let $D=\operatorname{End}(E_{v,0})\otimes\mathbb Q_\ell$, and let $\mathcal O_D=\operatorname{End}(E_{v,0})\otimes\mathbb Z_\ell$. Deuring's theorem identifies $D$ with the quaternion division algebra over $\mathbb Q_\ell$ and $\mathcal O_D$ with its maximal order; see \cite[Chapter~42]{Voight}. Composition with $\widehat f$ gives a $\mathbb Z_\ell$-module isomorphism $H_{v,0}\otimes\mathbb Z_\ell\to\mathcal O_D$, with inverse $x\mapsto m^{-1}f\circ x$, and $\operatorname{nrd}(\widehat f\circ\phi)=mQ(\phi)$.

Let $U/\mathbb Q_\ell$ be an unramified quadratic extension embedded in $D$. Write $\bar a$ for the Galois conjugate of $a\in U$. Choose $\Pi\in D$ such that
\[
\mathcal O_D=\mathcal O_U\oplus\mathcal O_U\Pi,
\qquad
\Pi^2=\ell,
\qquad
\Pi a=\bar a\Pi .
\]
Since $\ell>3$, we may write $U=\mathbb Q_\ell(\sqrt u)$ and $\mathcal O_U=\mathbb Z_\ell[\sqrt u]$ for a unit $u\in\mathbb Z_\ell^\times$ whose reduction modulo $\ell$ is a nonsquare. With respect to the basis $1,\sqrt u,\Pi,\sqrt u\Pi$, we have
\[
\operatorname{nrd}
(x_1+x_2\sqrt u+x_3\Pi+x_4\sqrt u\Pi)
=x_1^2-ux_2^2-\ell x_3^2+\ell ux_4^2.
\]

For \(x,y\in\mathcal O_D\), define
\[
B_{\mathrm{nrd}}(x,y)
=\operatorname{nrd}(x+y)-\operatorname{nrd}(x)
-\operatorname{nrd}(y).
\]
Its Gram matrix in this basis is \(\operatorname{diag}(2,-2u,-2\ell,2\ell u).\) Thus its elementary divisor valuations at $\ell$ are $(0,0,1,1)$, and its reduction modulo $\ell$ has rank two.

Under the preceding identification $\phi\mapsto\widehat f\circ\phi$, we have
\[
B_{\mathrm{nrd}}
(\widehat f\circ\phi,\widehat f\circ\psi)
=mB(\phi,\psi).
\]
Since $m=\deg f$ is prime to $\ell$, the same elementary divisor valuations and rank modulo $\ell$ hold for $B$. Let $u_1,\ldots,u_4$ be a $\mathbb Z$-basis of $H_{v,0}$. The local calculation gives
\[
\ell^2\mid
\det\bigl(B(u_i,u_j)\bigr)_{1\le i,j\le4}.
\]
Since the inner product associated with $Q$ is $B/2$,
\[
\operatorname{covol}(H_{v,0})
=
\frac14
\sqrt{\det\bigl(B(u_i,u_j)\bigr)_{1\le i,j\le4}}
\ge \frac{\ell}{4}.
\]
Minkowski's second theorem therefore gives
\[
\mu_{0,1}\mu_{0,2}\mu_{0,3}\mu_{0,4}
\gg \operatorname{covol}(H_{v,0})
\ge \ell/4.
\]

For any three $\mathbb Z$-linearly independent elements $\phi_1,\phi_2,\phi_3\in H_{v,0}$, the Gram matrix $(B(\phi_i,\phi_j))_{i,j\le3}$ has rank at most two modulo $\ell$, since $B$ has rank two modulo $\ell$. Its determinant is therefore divisible by $\ell$. Since $Q$ is positive definite, this determinant is a positive integer. Hadamard's inequality gives
\[
\ell
\le \det\bigl(B(\phi_i,\phi_j)\bigr)_{i,j\le3}
\le \prod_{i=1}^3 B(\phi_i,\phi_i)
=8\prod_{i=1}^3 Q(\phi_i).
\]
This proves the second assertion. Choosing independent elements $\phi_1,\phi_2,\phi_3$ with $Q(\phi_i)=\mu_{0,i}^2$, we obtain
\[
\mu_{0,1}\mu_{0,2}\mu_{0,3}\ge\sqrt{\ell/8}.
\]

Using the above estimates in \eqref{from-lemma4.2}, we get
\[
|H_{v, 0}(\le Y)|
\ll 1+\sqrt Y+\frac{Y}{\mu_{0,1}\mu_{0,2}}
+\frac{Y^{3/2}}{\sqrt\ell}+\frac{Y^2}{\ell}
\ll \frac{Y^2}{\ell}+\frac{Y^{3/2}}{\sqrt\ell}+Y+1.
\]
\end{proof}

\begin{prop}\label{ecadd:large-support}

Let $0<\theta<1/2$. Suppose $E_{v,0}$ and $E'_{v, 0}$ are both supersingular and $\ell>8Y^3$, then
\[
\#\{N\in[Y/2,Y]:(N,\ell)=1,\ H_{v,0}(N) \neq \emptyset\}
\ll_\theta \frac{Y}{(\log 3Y)^\theta}.
\] 
In particular, this estimate holds when $\Norm v >(8Y)^{3[K:\mathbb Q]}$.

\end{prop}

\begin{proof}

By Proposition~\ref{ecadd:ss-incidence}, any three independent elements $\phi_1, \phi_2, \phi_3$ in $H_{v, 0}$ satisfy
\[ 8Q(\phi_1)Q(\phi_2)Q(\phi_3)\geq \ell>8Y^3, \]
therefore,  all $\phi \in H_{v,0}$ with $Q(\phi) \le Y$ span a $\mathbb Q$-vector space $V$ of dimension at most two. Extend $V$, if necessary, to a two-dimensional $\mathbb Q$-subspace of $H_{v,0}\otimes\mathbb Q$. The restriction of $Q$ to its intersection with $H_{v,0}$ is an integral positive-definite binary quadratic form, so Lemma~\ref{ecadd:binary} gives the required bound. Finally, $\ell\ge q_v^{1/d_K}$ proves the last assertion.
\end{proof}

\subsection{Ternary deformation lengths.}

The following lemma relates the level of simultaneous lifting of homomorphisms to the discriminant of the lattice $H_{v, n}$. The key idea is to construct a ternary sublattice containing a vector of degree prime to $\ell$, whose Gram matrix has bounded $\ell$-adic Jordan exponents. By interpreting the simultaneous lifting locus  of three independent homomorphisms as a local special cycle and applying the Kudla--Rapoport length formula, we bound the lifting level in terms of these exponents. The desired estimate then follows from the geometry of numbers, which relates the covolume of the plane generated by the first two successive minima to the discriminant of $H_{v, n}$.

Throughout, we assume  $v\notin \cS_0$. Hence, the ring $W_v$ is unramified over $\mathbb Z_\ell$.

\begin{lem}\label{ecadd:ss-ternary}

Fix $n\ge0$. Assume that there exists $\phi\in H_{v,n}$ whose degree is prime to $\ell :=\ell_v$. Then
\[
(n+1)\log q_v\ll_K
\disc(H_{v, n})^{1/4}\bigl(\log q_v+\log(2\disc(H_{v, n}))\bigr).
\]

\end{lem}

\begin{proof}

Let $P \subseteq H_{v, n}$ be the saturation in $H_{v, n}$ of the plane spanned by the vectors realizing the first two minima $\mu_{n, 1}$ and $\mu_{n, 2}$. Choose a reduced basis $x_1,x_2$ of $P$, and write
\begin{equation}\label{eq:dP-bound}
d(P)=\sqrt{\det\bigl(\langle x_i,x_j\rangle\bigr)_{i,j\le2}}
\asymp\mu_{n, 1}\mu_{n, 2},\qquad \langle x,y\rangle=\tfrac12B(x,y).
\end{equation}

We claim that there exists $u\in H_{v, n}\setminus P$ with $Q(u)\in\mathbb Z_\ell^\times$ and $\|u\|\ll\ell \mu_{n, 4}$. Indeed, choose $w\in H_{v,n}$ congruent to $\phi$ modulo $\ell H_{v,n}$, so that $w$ is represented by coefficients between $0$ and $\ell-1$ in a reduced basis of $H_{v,n}$. This implies $||w||\ll \ell \mu_{n, 4}$. If $w\notin P$, take $u=w$; if $w\in P$, replace it by $w+\ell y$, where $y\notin P$ has length $\asymp\mu_{n,3}$.

Since $Q(u)$ is an $\ell$-adic unit, the Gram matrix $T$ of $u,x_1,x_2$ for $\langle\ ,\ \rangle=B/2$ has $\ell$-adic Jordan exponents $(0,a_2,a_3)$, where $0\le a_2\le a_3$. The ideal generated by its two-by-two minors is $(\ell^{a_2})$. This observation together with Hadamard's inequality gives
\begin{equation}\label{eq:dP-lower-bound}
\ell^{a_2/2}\ll d(P), \qquad \sqrt{\det T}\ll\ell\mu_{n,1}\mu_{n,2}\mu_{n,4}\ll\ell\sqrt{\disc(H_{v,n})}
\end{equation}
and hence $a_2+a_3+1\ll1+\log_\ell(2\ell\disc(H_{v, n})).$

For the two elliptic curves $E_{v, 0}$ and $E'_{v, 0}$ over $\overline{k}_v$, write $G_1,G_2$ for their respective $\ell$-divisible groups. Their joint deformation space is $\operatorname{Spf}W_v[[t_1,t_2]]$. Now suppose $ \phi:G_1\to G_2 $ is a homomorphism. Using the principal polarizations on $G_1$ and $G_2$, we obtain the dual homomorphism $ \phi^\vee:G_2\to G_1. $ Hence $\phi$ gives an endomorphism of $G_1\oplus G_2$  \( s(\phi):=\begin{pmatrix} 0 & \phi^\vee \\ \phi & 0 \end{pmatrix}.\) Then, $s(\phi)^2=\deg(\phi)\id$. Denote by $ \operatorname{Def}(G_1,G_2;u,x_1,x_2) $ the locus of deformations of the pair $(G_1,G_2)$ for which all three homomorphisms $u, x_1, x_2$ also lift. This deformation space can be identified with the completed local special cycle deformation space using Serre--Tate theory  \cite[(11.6)]{KudlaRapoportAHZ}. Since $T$ is positive definite of rank three, \cite[Proposition 11.3]{KudlaRapoportAHZ} makes this locus Artinian, of length $e_\ell(T)$, and the formula in \cite[Proposition 6.2]{KudlaRapoportAHZ} gives
\[
e_\ell(T)=
\begin{cases}
\displaystyle\sum_{i=0}^{a_2/2-1}(a_2+a_3-4i)\ell^i
+\dfrac{a_3-a_2+1}{2}\ell^{a_2/2},&a_2\text{ even},\\[3pt]
\displaystyle\sum_{i=0}^{(a_2-1)/2}(a_2+a_3-4i)\ell^i,&a_2\text{ odd}.
\end{cases}
\]
An empty sum is zero. When $a_2$ is even, anisotropy forces $a_3$ to be odd. In particular, when $a_2=0$ the formula reads $e_\ell(T)=(a_3+1)/2$. In all cases $e_\ell(T)\ll(a_2+a_3+1)\ell^{a_2/2}$, with an absolute implicit constant.

The given deformation modulo $\ell^{n+1}$ factors through this local Artin ring. The resulting homomorphism from the Artin ring onto $W_v/\ell^{n+1}W_v$ is surjective because it is a $W_v$-algebra homomorphism. Hence $n+1\le e_\ell(T)$. There is no ramification factor, since $v\notin \cS_0$. Multiplying by $\log q_v=f_v\log\ell$ with $f_v\le[K:\mathbb Q]$ and using \eqref{eq:dP-lower-bound} gives
\[
(n+1)\log q_v\ll_K d(P)\bigl(\log q_v+\log(2\disc(H_{v,n}))\bigr).
\]
Finally, by \eqref{eq:dP-bound}, $d(P)\ll\mu_{n,1}\mu_{n,2}\ll\disc(H_{v,n})^{1/4}$ proves the assertion.

\end{proof}

\section{CM approximation for varying isogeny degrees}\label{sec:cm-approximation}

In this section, we focus on cyclic isogenies in the lattices $H_{v, n}$ introduced in \Cref{sec:isogeny-lattices} and apply CM lifting theory to derive upper bounds on their lifting levels. More precisely, \Cref{ecadd:ss-deep}  shows that the existence of two independent isogenies with sufficiently large lifting levels enables us to lift an isogeny to characteristic 0 between CM elliptic curves. The Archimedean analogue of this result is established in \Cref{ecadd:complex-cluster}, where we show that if a point $y$ is sufficiently close to two distinct Hecke translates of a point $z$, then one can construct an isogeny between two CM elliptic curves.


\subsection{Cyclic kernels}\label{sec:further-isogeny}

Let $E_y$ and $E_z$ be elliptic curves over $K$. A place $v \in \Sigma_K$ is called a \textit{good place} if $E_y$ and $E_z$ both have good reduction at $v$. If $v$ is a good place, then $v$ is called ordinary (resp. supersingular) if both $E_y$ and $E_z$ have ordinary (resp. supersingular) reduction at $v$.

For the fixed curves $E_y,E_z$, choose $\cS_0$ as in the introduction. Thus $e_v=1$ and $\varpi_v=\ell_v$ may be chosen at every common good place $v\notin \cS_0$. 

For $(N,\ell_v)=1$ and $n\ge0$, let
\begin{equation}\label{eq:AvnN}
A_{v,n}(N)=\{C\subseteq E_{y,v}[N]:C\text{ is cyclic of order }N,\ (E_{y,v}/C)_{n}\simeq E_{z,v,n}\},
\end{equation} 
which is the set of  cyclic subgroup schemes $C\subseteq E_{y,v}[N]$ of order $N$ for which $(E_{y,v}/C)_n\simeq E_{z,v,n}$. Here the subgroups are defined over $W_v$, and $(E_{y,v}/C)_n$ denotes base change to $W_{v,n}$.

With $E=E_y$ and $E'=E_z$, we have 
\[
|A_{v,n}(N)|=
\frac{\#\{\phi\in H_{v, n}(N):\varphi\text{ cyclic}\}}
     {|\operatorname{Aut}_{W_{v, n}}(E_{z,v, n})|},
\] 
and therefore
\begin{equation}\label{A-in-H}
|A_{v,n}(N)|\le |H_{v,n}(N)|.
\end{equation}

\subsection{Bounding the isogeny lifting levels}

We prove in this section some effective results generalizing the work of \cite{Charles}.

\begin{definition}
Let $\alpha \not\in \Z$ be an algebraic integer, and $v$ a finite place. We say that $\alpha$ satisfies condition $(P_v)$ if the index of $\Z[\alpha]$ in its integral closure in $\Q[\alpha]$ is prime to $\ell_v$.
\end{definition}

\begin{prop}\cite[Proposition 5.10]{Charles}  
\label{Charles5.10} Suppose that $E_{v, 0}$ is supersingular. Let $N\ge1$ be an integer, and let $k=\lfloor\log_{\ell_v}N\rfloor$. Let $n\ge(4+k)e_v$ 
be an integer, and let $\phi_{v,n}:E_{v,n}\to E_{v,n}$ be a non-scalar isogeny of degree $N$. Then, there exists an isogeny 
$$\alpha_{v, n-ke_v}: E_{v, n-ke_v} \rightarrow E_{v, n-ke_v}$$
satisfying condition $(P_v)$ and 
such that the pair
$(E_{v, n - (4+k)e_v}, \alpha_{v, n-(4+k)e_v})$ lifts uniquely to a pair $(E_{\text{CM}}, \phi_{\text{CM}})$ over $W_v$, where $E_{CM}$ is a CM-elliptic curve. Furthermore, we can choose $\alpha_{v, n-ke_v}$ with degree at most $1 + 3N$.
\end{prop}

\begin{prop}\cite[Proposition 5.11]{Charles} \label{charles5.11} Let $M$ and $M'$ be two positive integers,  let $E_v$ and $E'_v$ be two elliptic curves over $W_v$ with self-isogenies of degree $M$ and $M'$ respectively, both satisfying condition $(P_v)$. Assume that $E_v$ and $E'_v$ are not isomorphic, and let $n$ be a non-negative integer such that $E_{v,n}$ and $E'_{v,n}$ are isomorphic over $W_{v, n}$. Then,
$$ \ell_v^{2n} \leq 4M M'.$$
\end{prop}

The following lemma can be viewed as an effective version of the equidistribution result of \cite[Proposition 5.16]{Charles}, showing that for a fixed prime $v$, the number of degrees $N\le Y$ for which $z$ is  $v$-adically close to $|t_{N*}y|$ is small.
\begin{lem}\label{ecadd:ss-deep}  

There is a constant $C_0$, depending only on $K$, with the following property. Let
\[
 h_v(Y)=\left\lceil C_0\left(1+\frac{\log Y}{\log \Norm v}\right)\right\rceil.
\]

For every common place $v$ of good supersingular reduction with $e_v=1$ and $\ell_v>3$, we have
\begin{equation}\label{eq:hvy-depth-bound}
     \#\{1\le N\le Y:(N,\ell_v)=1,\ A_{v,h_v(Y)}(N) \neq \emptyset\}
 \ll_\theta\frac{Y}{(\log(3Y))^\theta}
 \qquad(0<\theta<1/2).
\end{equation}
The estimate is uniform in $v$ and $Y\ge3$.

\end{lem}

\begin{proof}

Let $\ell=\ell_v$ and write $q_v=\Norm v =\ell^{f_v}$. 
Let 
\[
m:=h_v(Y)=\left\lceil C_0\left(1+\frac{\log_\ell(Y)}{f_v}\right)\right\rceil.
\]
Since $f_v\le d_K$, taking $C_0$ large enough with respect to $d_K$ gives $m\ge12+10 \log_\ell(Y)$. 

Since $v$ is unramified over $\ell$, we can choose $\varpi_v=\ell$.

Let $\cS_v(Y)$ denote the set counted in the left side of \eqref{eq:hvy-depth-bound},
and $N \in \cS_v(Y)$. Choose a cyclic subgroup scheme $C_N\subseteq E_{y,v}[N]$ of order $N$ and an isomorphism
\[
\iota_N:(E_{y,v}/C_N)_m\xrightarrow{\sim}E_{z,v,m}.
\]
Let $\phi_{N, v, m}$ be the composition
\[
\phi_{N, v, m}: E_{y,v,m}\longrightarrow(E_{y,v}/C_N)_m
\xrightarrow{\iota_N}E_{z,v,m},
\]
where the first map is the base change of the quotient map. Then $\phi_{N,v,m}$ is a cyclic isogeny of degree $N$ with kernel $(C_N)_m$, the reduction of $C_N$ modulo $\ell^{m+1}W_v$.
Let
\[
\phi_{N, v, 0}: E_{y,v,0}\longrightarrow E_{z,v,0}
\]
be the reduction of $\phi_{N, v, m}$.
Then, $\phi_{N, v, 0} \in H_{v,0}$ with kernel $(C_N)_0$, which is cyclic of order $N$.

We say an element is primitive in $H_{v,0}$, if it cannot be written as $a\gamma$ with $\gamma\in H_{v,0}$ and $|a|>1$ an integer. We claim that $\phi_{N,v,0}$ is primitive in $H_{v,0}$. Indeed, if $\phi_{N,v,0}=a\gamma$ for some $\gamma\in H_{v,0}$ and an integer $|a|>1$, then $a^2\mid N$. Hence $(a,\ell)=1$, and the kernel of $\phi_{N,v,0}$ contains $E_{y,v,0}[a]$, which is not cyclic. This is a contradiction.

Clearly, the assertion is immediate if $|\cS_v(Y)| \leq 1$. Therefore, we may take $N_0 \neq N_1 \in \cS_v(Y).$  If $\phi_{N_0,v,0}$ and $\phi_{N_1,v,0}$ were linearly dependent over $\Q$, their primitivity would imply $\phi_{N_1,v,0}=\pm\phi_{N_0,v,0}$. Taking degrees gives $N_1=Q(\phi_{N_1,v,0})=Q(\phi_{N_0,v,0})=N_0$, a contradiction. Thus they are linearly independent over $\Q$.
Let
\[
\alpha_{v,m}=\widehat{\phi}_{N_0,v,m}\circ\phi_{N_1,v,m}
\in\operatorname{End}(E_{y,v,m}).
\]
Then $\deg \alpha_{v,m}=N_0N_1\le Y^2$, and the reduction of $\alpha_{v,m}$ to $W_{v, 0}$  
is non-scalar. Indeed, if the reduction of $\alpha_{v,m}$ to the special fiber is $[a]$ for some integer $a$, composing on the left with $\phi_{N_0,v,0}$ would give $N_0\phi_{N_1,v,0}=a\phi_{N_0,v,0}$, contradicting  linear independence.

Let $k:=\lfloor\log_\ell(N_0N_1)\rfloor\le2 \log_\ell(Y)$. Then $m\geq 4+k$. Applying 
Proposition \ref{Charles5.10} 
to $E_{y,v,m}$ and $\alpha_{v,m}$ gives a CM elliptic scheme $E_{{\rm CM}, v}/W_v$ and a nonscalar endomorphism $\beta_{\text{CM}, v} :E_{{\rm CM}, v}\to E_{{\rm CM}, v}$ such that 
$\deg \left( \beta_{CM, v} \right)\le1+3N_0N_1$, the order $\mathbb Z_\ell[\beta_{CM, v}]$ is maximal in $\mathbb Q_\ell[\beta_{CM, v}]$, and there is an isomorphism  $\iota:  E_{{\rm CM}, v, m'} \xrightarrow{\sim}E_{y,v,m'}$, where $m'=m-4-k$.

If $N \in \mathcal{S}_v(Y)$, then the inverse image \(\iota^{-1}\bigl((C_{N})_{m'}\bigr)\subseteq (E_{{\rm CM}, v}[N])_{m'}\)
is a cyclic subgroup scheme of order $N$. Since $(N,\ell)=1$, the group scheme $E_{{\rm CM}, v}[N]$ is finite \'etale over the strictly Henselian ring $W_v$. Reduction modulo $\ell^{m'+1}$ 
induces an equivalence on finite \'etale schemes, so this subgroup lifts uniquely over $W_v$, and we obtain a unique subgroup scheme $K_{N}\subseteq E_{{\rm CM}, v}[N]$, which is cyclic of order $N$, and such that
\[
(K_{N})_{m'}=\iota^{-1}\bigl((C_{N})_{m'}\bigr).
\]
 Then, $E_{{\rm CM}, v}/K_{N}$ is also a CM curve over $W_v$,  and let $\psi_{N}:E_{{\rm CM}, v}\to E_{{\rm CM}, v}/K_N$ be the quotient map. 
 Since quotients commute with base change, $\iota$ induces isomorphisms
\[
(E_{{\rm CM}, v}/K_{N})_{m'}\simeq(E_{y,v}/C_{N})_{m'}
\simeq E_{z,v,m'},
\]
where the second isomorphism is obtained by reducing $\iota_N$ to $W_{v,m'}$. The isogeny $\psi_{N}$ induces an isomorphism of $\mathbb Z_\ell$-algebras
\[
\operatorname{End}(E_{{\rm CM}, v})\otimes\mathbb Z_\ell
\xrightarrow{\sim}
\operatorname{End}(E_{{\rm CM}, v}/K_{N})\otimes\mathbb Z_\ell,
\qquad
x\longmapsto N^{-1}\psi_{N}\circ x\circ\widehat{\psi}_{N}.
\]
Its inverse sends $y$ to $N^{-1}\widehat{\psi}_{N}\circ y\circ\psi_{N}$. Define
\[
\beta_{N}=\psi_{N}\beta_{{\rm CM}, v}\widehat\psi_{N}\in\operatorname{End}(E_{{\rm CM}, v}/K_{N}),
 \qquad \deg\beta_{N}=N^2\deg\beta_{{\rm CM}, v}\le4Y^4.\]
Under the above isomorphism, $N \beta_{{\rm CM}, v}$ maps to $\beta_{N}$. Since $N \in\mathbb Z_\ell^\times$, we have \(\mathbb Z_\ell [\beta_{{\rm CM}, v}]=\mathbb Z_\ell[N \beta_{{\rm CM}, v}].\) It follows that $\beta_{N}$ is nonscalar and that $\mathbb Z_\ell[\beta_{N}]$ is the maximal order in $\mathbb Q_\ell[\beta_{N}]$; see also \cite[Lemma~5.6]{Charles}.

Suppose for a contradiction that 
$E_{{\rm CM}, v}/K_{N_1}$ is not isomorphic to $E_{{\rm CM}, v}/K_{N_0}$. 
Applying 
Proposition \ref{charles5.11}
to their common reduction $E_{y,v,m'}$ gives
\begin{align} \label{from5.11} \ell^{2m'} \le4\deg\beta_{N_1}\deg\beta_{N_0} \le64Y^8.\end{align}
Since $m\ge12+10 \log_\ell(Y)$ and $k\le2 \log_\ell(Y)$, we have
\[
m'=m-4-k\ge8+8 \log_\ell(Y), 
\]
and
\[
\ell^{2m'}\ge\ell^{16}Y^{16}>64Y^8,
\]
which contradicts \eqref{from5.11}. 
Then, $E_{CM, v}/K_{N}$ is independent of the choice of $N$, which gives a homomorphism $E_{CM, v} \rightarrow
E_{CM, v}/K_N$ of degree $N$ for every  degree $N\in \cS_v(Y)$. \\

By construction, the generic fibers of $E_{{\rm CM}, v}$ and $E_{{\rm CM}, v}/K_N$ are isogenous CM elliptic curves in characteristic zero, and their geometric Hom group has rank two, with a positive definite integral binary degree form. Then any $N \in \mathcal{S}_v(Y)$ is represented by this form, so Lemma~\ref{ecadd:binary} proves the assertion. Its bound is independent of the form, and hence uniform in $v$ and $Y$.

\end{proof}

The next lemma implies that at a fixed complex embedding of $K$, the number of integers $N$ in a dyadic interval for which the Hecke orbit $\lvert t_{N^*}y\rvert$ contains a point close to $z$ is small. This can be viewed as an effective version of \cite[Proposition~5.22]{Charles}.

\begin{lem}\label{ecadd:complex-cluster} 

Assume that $y,z\notin\{0,1728\}$ and fix a complex embedding of $K$. We denote by $| \cdot |$ the corresponding absolute value. For $D\ge 12$ and $Y\ge3$, let
\[
\mathcal B(Y)=
\{N\in[Y/2,Y]\cap\mathbb Z:
\exists\alpha\in|t_{N^*}y| \mbox{ such that } |\alpha-z|\le N^{-D}\}.
\]

Then for every fixed $D$ and $\theta$ with $0<\theta<1/2$,
\[
|\mathcal B(Y)|\ll_{y,z,K,\theta,D}\frac{Y}{(\log Y)^\theta}.
\]

\end{lem}

\begin{proof}

For each $N\in\mathcal B(Y)$, choose $\alpha_N\in|t_{N^*}y|$ such that $|\alpha_N-z|\le N^{-D}$. We may assume that $Y$ is sufficiently large in terms of the fixed curves, the embedding, and $D$, since bounded values of $Y$ can be absorbed into the implied constant. If $\mathcal B(Y)$ has at most one element, the required estimate is immediate. We may therefore choose distinct integers $N_1,N_2\in\mathcal B(Y)$. Since $N_i\in[Y/2,Y]$, we have $|\alpha_{N_i}-z|\le2^DY^{-D}$. As $D>2$, the hypotheses of \cite[Corollary~5.20]{Charles} hold for sufficiently large $Y$. We then obtain a CM elliptic curve $E_{\mathrm{CM}}$ with a cyclic self-isogeny $\beta$ satisfying
\[
1<\deg\beta\le N_1N_2\le Y^2,
\qquad
|j(E)-y|\ll_D Y^{1-D}.
\]

Let $\mathfrak H$ be the upper half-plane. Since $y, z\notin \{0, 1728\}$, we can choose $\tau_y,\tau_z\in\mathfrak H$ with $j(\tau_y)=y$ and $j(\tau_z)=z$, and fixed compact neighborhoods $U_y,U_z$ of $\tau_y, \tau_z$, respectively, on which $j$ is biholomorphic onto its image. Choose $\tau_{E_{\mathrm{CM}}}\in U_y$ with $j(\tau_{E_{\mathrm{CM}}})=j(E_{\mathrm{CM}})$, 
and identify \(E_{\mathrm{CM}}=\mathbb C/(\mathbb Z\tau_{E_{\mathrm{CM}}}+\mathbb Z).\) 

For each $N\in\mathcal B(Y)$, choose a matrix
\[
g_N=
\begin{pmatrix}
a_N&b_N\\
c_N&d_N
\end{pmatrix}
\in M_2(\mathbb Z)
\]
whose entries have greatest common divisor $1$ and $\det g_N=N$, such that $j(g_N\tau_y)=\alpha_N$ and $g_N\tau_y\in U_z$. Here $g_N$ acts on $\mathfrak H$ by fractional linear transformations. Let
\[
E'_{\operatorname{CM}, N}=\mathbb C/(\mathbb Z(g_N\tau_{E_{\mathrm{CM}}})+\mathbb Z).
\]
The map $\tau\mapsto N\tau/(c_N\tau_{E_{\operatorname{CM}}}+d_N)$ induces an isogeny $\psi_N:E_{\mathrm{CM}}\to E'_{\operatorname{CM}, N}$. To see this, it suffices to check the generators $1, \tau_E$ are mapped to $\Z (g_N\tau_{E_{\operatorname{CM}}})+\Z$. Its matrix relative to the ordered bases $(\tau_{E_{\operatorname{CM}}},1)$ and $(g_N\tau_{E_{\operatorname{CM}}},1)$ is $\left(\begin{smallmatrix}d_N&-c_N\\-b_N&a_N\end{smallmatrix}\right)$, which has determinant $N$ and relatively prime entries. Thus $\psi_N$ has degree $N$ and cyclic kernel.

Let $d_{\mathfrak H}$ denote hyperbolic distance. Since $g_N$ preserves this distance,
\[
\begin{aligned}
d_{\mathfrak H}(g_N\tau_{E_{\operatorname{CM}}},\tau_z)
&\le d_{\mathfrak H}(g_N\tau_{E_{\operatorname{CM}}},g_N\tau_y)
   +d_{\mathfrak H}(g_N\tau_y,\tau_z)\\
&=d_{\mathfrak H}(\tau_{E_{\operatorname{CM}}},\tau_y)
   +d_{\mathfrak H}(g_N\tau_y,\tau_z)\\
&\ll |j(E_{\operatorname{CM}})-y|+|\alpha_N-z|
\ll_D Y^{1-D}.
\end{aligned}
\]

For sufficiently large $Y$, all $g_N\tau_{E_{\operatorname{CM}}}$ lie in a fixed compact subset of $U_z$. Hence
\begin{equation}\label{eq:uniform-N}
|j(E'_{\operatorname{CM}, N})-z| \ll d_{\mathfrak H}(g_N\tau_{E_{\operatorname{CM}}},\tau_z) \ll_D Y^{1-D},
\end{equation}
uniformly in $N\in\mathcal B(Y)$.

Let $\gamma_N=\psi_N\circ\beta\circ\widehat{\psi}_N$. The endomorphism $\gamma_N$ is nonscalar. Otherwise, $\widehat\psi_N\circ\gamma_N\circ\psi_N=N^2\beta$ would imply $\beta\in\operatorname{End}(E_{\operatorname{CM}})\cap\mathbb Q=\mathbb Z$, a contradiction. Moreover, 
\[
\deg\gamma_N=N^2\deg\beta\le Y^4.
\]

Let $r_N$ be the greatest common divisor of the entries of its matrix relative to an integral basis of the period lattice of $E'_{\operatorname{CM}, N}$. Dividing this matrix by $r_N$ gives an integral matrix, and division by $r_N$ preserves complex linearity. Hence $\gamma_N/r_N$ is still a nonscalar endomorphism of $E'_{\operatorname{CM}, N}$. Its matrix also has relatively prime entries, so its kernel is cyclic. Let
\[
M_N=\deg(\gamma_N/r_N)
=\frac{\deg\gamma_N}{r_N^2}\le Y^4.
\]
If $M_N=1$, this endomorphism would be a nonscalar automorphism, forcing $j(E'_{\operatorname{CM}, N})\in\{0,1728\}$. This is impossible, since as  $Y\to \infty$, by \eqref{eq:uniform-N}, all $j(E'_{\operatorname{CM}, N})$ converge uniformly to $z\notin\{0,1728\}$. Thus $1<M_N\le Y^4$. All the invariants $j(E'_{\operatorname{CM}, N})$ lie in a fixed compact neighborhood of $z$ disjoint from $\{0,1728\}$.

If two targets $E'_{\operatorname{CM}, N_1}, E'_{\operatorname{CM}, N_2}$ were nonisomorphic, \cite[Proposition~5.21]{Charles} gives
\[
|j(E'_{\operatorname{CM}, N_1})-j(E'_{\operatorname{CM}, N_2})|
\ge \frac{c}{M_{N_1}M_{N_2}}
\ge cY^{-8},
\]
where $c>0$ depends only on that neighborhood. On the other hand, by \eqref{eq:uniform-N},
\[
|j(E'_{\operatorname{CM}, N_1})-j(E'_{\operatorname{CM}, N_2})|
\ll_D Y^{1-D}=o(Y^{-8}),
\]
because $D\ge12$. This is a contradiction for sufficiently large $Y$. Thus all the targets are isomorphic to one CM elliptic curve $E'_{\operatorname{CM}}$.

The $\Z$-module $\operatorname{Hom}(E_{\operatorname{CM}}, E'_{\operatorname{CM}})$ has rank two. Choose a $\mathbb Z$-basis $u_1,u_2$, and let $Q(a,b)=\deg(au_1+bu_2)$. For each $N\in\mathcal B(Y)$, composing $\psi_N$ with an isomorphism $E'_{\operatorname{CM}, N}\simeq E'_{\operatorname{CM}}$ gives a homomorphism of degree $N$. Hence $N$ is represented by $Q$. Lemma~\ref{ecadd:binary} therefore gives
\[
\begin{aligned}
|\mathcal B(Y)|
&\le \#\{1\le n\le Y:n\text{ is represented by }Q\}\\
&\ll \frac{Y\log\log(3Y)}{\sqrt{\log(3Y)}}
\ll_\theta \frac{Y}{(\log Y)^\theta}.
\end{aligned}
\]
The bound in Lemma~\ref{ecadd:binary} is uniform in $Q$, which proves the assertion.

\end{proof}

\section{Local contributions and the global lower bound}\label{sec:global-bound}

In this section, we will complete the proof of \Cref{theorem:main-theorem}. Throughout, we fix geometrically non-isogenous elliptic curves $E_y,E_z/K$ with $y=j(E_y)$, $z=j(E_z)$. 
We retain the fixed set $\cS_0$ of common good places defined in the introduction and recall the notation from \Cref{sec:places}.

\subsection{Weighted local contributions}\label{sec:Weighted local contributions}

 We view $y,z\in K$ as $K$-rational points of the generic fiber $X(1)_K$ under the $j$-invariant. Let $\mathcal Y$ and $\mathcal Z$ be the scheme-theoretic closures of these points in $X(1)_{\mathcal O_K}$, respectively. For a finite place $v$, define
\[
 I_v(N)=\sum_{x\mapsto v}
 i_x(\mathcal Z,t_{N^*}\mathcal Y)\log |k(x)|,
\]
where the sum runs over the closed points $x\in\mathcal Z\cap t_{N^*}\mathcal Y$ lying over $v$, $i_x$ is the local intersection multiplicity and $k(x)$ is the residue field of $x$.

For each embedding $\sigma:K\hookrightarrow\mathbb C$, write
\[
 t_{N^*}\sigma(y)=\sum_{i=1}^{e_N}\alpha_{\sigma,i},
 \qquad j(\tau_{\sigma,i})=\alpha_{\sigma,i},
 \qquad \tau_{\sigma,i}\in\mathbb H.
\]

Let $\Delta$ be the usual weight-$12$ cusp form, with Petersson norm $\|\Delta(\tau)\|=|\Delta(\tau)|(\operatorname{Im}\tau)^6$, and define
\[
 G_\sigma(N)=-\sum_{i=1}^{e_N}
 \log\!\left(
 |\sigma(z)-\alpha_{\sigma,i}|\,
 \|\Delta(\tau_{\sigma,i})\|
 \right),
 \qquad
 G_\infty(N)=\sum_{\sigma:K\hookrightarrow\mathbb C}G_\sigma(N).
\]
The last sum is over all embeddings, including both embeddings in each complex conjugate pair.

Let $v$ be a common good place and assume that $(N,\ell_v)=1$.  Since $E_{y,v}[N]$ is finite \'etale and $W_v$ is strictly henselian, $E_{y,v}[N]$ is a constant group scheme. Every geometric cyclic subgroup therefore extends uniquely to a finite \'etale subgroup $C\subseteq E_{y,v}[N]$ over $W_v$. 
Then, 
\begin{align} \label{IvN-second}
 I_v(N) = \ord_{\varpi_v}(\Phi_N(y, z))\cdot \log q_v =\log q_v \sum_{\substack{C\subseteq E_{y,v}[N]}}
 \operatorname{ord}_{\varpi_v}(j(E_{y, v}/C)-z),
\end{align}
where $C$ is cyclic and \(|C|=N\). 

Denote by
\[
\operatorname{Iso}_{v,n}(E_{y, v}/C,E_{z,v}):=\operatorname{Iso}_{W_{v,n}}\bigl((E_{y, v}/C)_n,E_{z,v,n}\bigr).
\]
By \cite[Proposition 2.3]{GrZa1985} (see also \cite[\S4.2, immediately before~(4.3)]{Charles}), and the bound $24$ for the cardinality of a nonempty isomorphism set, we have
\begin{equation}\label{eq:Gross-Zagier}
 \operatorname{ord}_{\varpi_v}(j(E_{y, v}/C)-z)
 =\frac12\sum_{n\ge0} |\operatorname{Iso}_{v,n}(E_{y, v}/C,E_{z,v})|
 \le12\sum_{n\ge0}
 \mathbf1_{\{\operatorname{Iso}_{v,n}(E_{y, v}/C,E_{z,v})\ne\emptyset\}},
\end{equation}
where for any two curves $E_v$ and $E'_v$ over $W_v$, 
$$\operatorname{Iso}_{v,n}(E_{v, n}, E'_{v, n}) \subseteq \operatorname{H}_{v,n}:= \operatorname{H}_{v,n}(E_{v,n}, E'_{v,n})$$
is the finite subgroup of invertible elements. 

For $(N,\ell_v)=1$ and $n\ge0$, we recall from \eqref{eq:AvnN} that
\begin{equation*}
A_{v,n}(N)=\{C\subseteq E_{y,v}[N]:C\text{ is cyclic of order }N,\ (E_{y,v}/C)_{n}\simeq E_{z,v,n}\}.
\end{equation*} 

Then, summing \eqref{eq:Gross-Zagier} over $C$,
we obtain
\begin{equation}\label{ecadd:local-length}
 I_v(N)\le12 \log q_v\sum_{n\ge0}|A_{v,n}(N)|,
 \qquad |A_{v,n}(N)|\le e_N.
\end{equation}

The next theorem bounds the number of degrees for which a positive proportion of the cyclic isogenies lift to level $a_v(Y)$. Its constants are uniform in the place $v$.

\begin{theorem}\label{ecadd:ss-shallow} 
Fix $1/2<b<1$ and  $\rho$ such that $1<\rho<2b$. Let 
\[
 a_v(Y):=\left\lceil\frac{(\log Y)^b}{\log \Norm v}\right\rceil.
\]
There are effective constants $Y_0\ge3$ and $C_1>0$, depending only on $K,b,\rho$, such that for every common good place $v\notin \cS_0$, every $Y\ge Y_0$, and every $0<\varepsilon\le1$, we have
\[
 B_v(Y) := \#\{N\in[Y/2,Y]:(N,\ell_v)=1,\ |A_{v,a_v(Y)}(N)|\ge\varepsilon e_N\}
 \le\frac{C_1Y}{\varepsilon(\log 3Y)^\rho}.
\]

\end{theorem}

\begin{proof}

We use the counting argument of \cite[Lemma~4.2]{Charles}, together with Lemma~\ref{ecadd:ss-ternary}; compare \cite[Theorem~5.3]{SplittingLowerBound}.

Since $e_N\ge N\ge Y/2$, \eqref{A-in-H} gives
\begin{equation}\label{eq:shallow-count-comparison}
\frac{\varepsilon B_v(Y)Y}{2} \le \sum_{\substack{Y/2\le N\le Y\\(N,\ell_v)=1}} |A_{v,a_v(Y)}(N)| \le |H_{v,a_v(Y)}(\le Y)|.
\end{equation}

If the reductions are not isogenous, then $B_v(Y)=0$. We may therefore assume that they are isogenous. In the ordinary case, $H_{v,0}$ has rank two. Since every nonzero vector has degree at least one, Lemma~\ref{count-lattice-points} gives
\[
|H_{v,a_v(Y)}(\le Y)| \le |H_{v,0}(\le Y)| \ll Y.
\]
\Cref{eq:shallow-count-comparison} therefore gives
$B_v(Y)\ll\varepsilon^{-1}$. Since $(\log(3Y))^\rho=o(Y)$, this proves the asserted bound after increasing $C_1$ and $Y_0$.

We now assume that the reductions are supersingular.
Suppose that \[B_v(Y) >C_1Y/(\varepsilon (\log{3Y})^\rho),\] where $C_1\ge1$ is fixed independently of $v,Y,\varepsilon$. The lattice $H_{v,a_v(Y)}$ has rank four, and every nonzero vector has degree at least one. Lemma~\ref{count-lattice-points} therefore gives
\begin{equation}\label{eq:shallow-lattice-bound}
\frac{C_1Y^2}{2(\log(3Y))^\rho} < |H_{v,a_v(Y)}(\le Y)| \ll \frac{Y^2}{\sqrt{\disc(H_{v,a_v(Y)})}}+Y^{3/2}.
\end{equation}
Since $Y^{3/2}=o(Y^2/(\log{Y})^\rho)$, by increasing $Y_0$, \Cref{eq:shallow-lattice-bound} gives
\[
\sqrt{\disc(H_{v, a_v(Y)})}\ll (\log{Y})^\rho.
\]

The proof of Proposition~\ref{ecadd:ss-incidence} gives $\operatorname{covol}(H_{v,0})\ge\ell_v/4$. Since $H_{v,a_v(Y)}$ is a full rank sublattice of $H_{v,0}$, we obtain
\[
 \frac{\ell_v}{4} \le \operatorname{covol}(H_{v,0}) \le \sqrt{\disc(H_{v,a_v(Y)})} \ll (\log Y)^\rho.
\]
As $q_v=\ell_v^{f_v}$ and $f_v\le d_K$, this implies
\[
 \log q_v\ll_{K,\rho}\log\log Y
\]
for sufficiently large $Y$. Since $B_v(Y)>0$, equation~\eqref{A-in-H} gives a homomorphism in $H_{v,a_v(Y)}$ whose degree is prime to $\ell_v$. Lemma~\ref{ecadd:ss-ternary} therefore yields
\begin{align*} (\log{Y})^b\le (a_v(Y)+1)\log q_v &\ll_K \disc(H_{v,a_v(Y)})^{1/4} \bigl(\log q_v+\log(2\disc(H_{v,a_v(Y)})^{1/2})\bigr) \\ &\ll_K (\log{Y})^{\rho/2}\bigl(\log q_v+\log{\log{Y}} \bigr), \end{align*}
and hence
\[
 (\log{Y})^{b-\rho/2}\ll_{K,b,\rho}\log q_v+\log{\log{Y}}.
\]
Combining this with the preceding bound for $\log q_v$ gives
\[
 (\log Y)^{b-\rho/2}\ll_{K,b,\rho}\log\log Y,
\]
which is impossible for sufficiently large $Y$, since $b-\rho/2>0$ by hypothesis. This proves the asserted bound for $B_v(Y)$.

\end{proof}

At a fixed good place, including a place in $\cS_0$, the filtration of Proposition~\ref{ecadd:fixed-structure} gives the following weighted estimate.

\begin{lem}\label{ecadd:fixed-good}
Let $v \in \Sigma_K$ be a good place. For every $0<\theta<1/2$ and $\delta>0$, we have
\[
 \#\left\{ N\in[Y/2,Y] : (N,\ell_v)=1,\ I_v(N)>\delta e_N\log N \right\} \ll_{v,\theta,\delta}\frac{Y}{(\log 3Y)^\theta}
\]
for all sufficiently large $Y$, depending on $v$, $\theta$, and $\delta$.

\end{lem}

\begin{proof}
If the reductions are not isogenous, the assertion follows from \eqref{ecadd:local-length}. Assume that they are isogenous. By Proposition~\ref{ecadd:fixed-structure} (2), there is a constant $c_v>0$ such that, for
\[
 h=\left\lceil c_v(1+\log Y)\right\rceil,
\]
the vectors in $H_{v,h}$ of degree at most $Y$ span a $\mathbb Q$-vector subspace of $H_{v,h}\otimes_{\mathbb Z}\mathbb Q$ of dimension at most two. Choose a two-dimensional $\mathbb Q$-subspace of $H_{v,h}\otimes_{\mathbb Z}\mathbb Q$ containing these vectors. Apply Lemma~\ref{ecadd:binary} to the restriction of $Q$ to the intersection of this subspace with $H_{v,h}$. Hence
\begin{equation}\label{eq:first-counting-h} \#\{1\le N\le Y:(N,\ell_v)=1,\ A_{v,h}(N) \neq \emptyset\} \ll_{\theta}\frac{Y}{(\log 3Y)^\theta}. \end{equation}
Let $a$ be the fixed level in Proposition~\ref{ecadd:fixed-structure}. By part~(3) of Proposition~\ref{ecadd:fixed-structure}, with $r,r'$ as in that proposition, we have $r-r'\ge1$ and
\[
 \operatorname{covol}(H_{v,a+ke_v}) =\ell_v^{(r-r')k}\operatorname{covol}(H_{v,a}).
\]
Choose
\[
 k=\max\left\{0,\left\lceil \frac{\log\log Y-\log\operatorname{covol}(H_{v,a})} {(r-r')\log\ell_v} \right\rceil\right\}.
\]
Then
\begin{equation}\label{eq:k-bound-aY} a_Y=a+ke_v\ll_v1+\log\log Y \mbox{ and } \operatorname{covol}(H_{v,a_Y})\ge\log Y. \end{equation}

Every nonzero vector has degree at least one. Lemma~\ref{count-lattice-points} and \eqref{bound-disc} give \begin{equation}\label{eq:aYbound} \sum_{\substack{1\le N\le Y\\(N,\ell_v)=1}} |A_{v,a_Y}(N)| \le |H_{v,a_Y}(\le Y)| \ll \frac{Y^2}{\log Y}+Y^{3/2}. \end{equation}
Since $e_N\ge N\ge Y/2$ on $[Y/2,Y]$, for any $0<\varepsilon\le1$, \eqref{eq:aYbound} gives
\begin{equation} \label{eq:second-counting-aY} \#\left\{ N\in[Y/2,Y]\cap\mathbb Z: (N,\ell_v)=1,\ |A_{v, a_Y}(N)|\ge\varepsilon e_N \right\} \ll \varepsilon^{-1} \left(\frac{Y}{\log Y}+\sqrt Y\right). \end{equation}
Fix
\[
 0<\varepsilon\le\min\left\{\frac12,\frac{\delta}{48c_v\log q_v}\right\}.
\]
This choice depends only on $v$ and $\delta$. For sufficiently large $Y$, we have $a_Y<h$. For every integer $N\in[Y/2,Y]$ prime to $\ell_v$ outside the two sets \eqref{eq:first-counting-h} and \eqref{eq:second-counting-aY} estimated above, we have
\[
 |A_{v,n}(N)| \le \begin{cases} e_N,&0\le n<a_Y,\\ \varepsilon e_N,&a_Y\le n<h,\\ 0,&n\ge h. \end{cases}
\]
By \eqref{ecadd:local-length},
\[
 I_v(N) \le 12e_N\log q_v \bigl(a_Y+\varepsilon(h-a_Y)\bigr) \le \delta e_N\log N
\]
for sufficiently large $Y$, since $a_Y=o(\log Y)$, $h=c_v\log Y+O_v(1)$, and $\log N=\log Y+O(1)$ on $[Y/2,Y]$. The number of removed integers is
\[
 O_\theta\left( \frac{Y}{(\log 3Y)^\theta} +\frac{Y}{\varepsilon\log Y} +\frac{\sqrt Y}{\varepsilon}\right) = O_{v,\theta,\delta}\left(\frac{Y}{(\log 3Y)^\theta}\right),
\]
since $\varepsilon$ is fixed and $0<\theta<1/2$.
\end{proof}


\begin{lem}\label{ecadd:arch}
Assume $y,z\notin\{0,1728\}$. Fix $0<\theta<1/2$ and $\varepsilon>0$. For every sufficiently large $Y$, all but $O_{E, E', K, \theta, \varepsilon}(Y/(\log 3Y)^\theta)$ integers $N\in[Y/2,Y]$ satisfy
\[
 G_\infty(N)\le\varepsilon e_N \log N.
\]
\end{lem}

\begin{proof}
Apply Lemma~\ref{ecadd:complex-cluster} with $D=12$ at every embedding $\sigma:K\hookrightarrow\mathbb C$. Outside a set of $O_{\theta, y, z, K}(Y/(\log Y)^\theta)$ integers $N\in[Y/2,Y]$, we have that for \(1\le i\le e_N\) and every $\sigma$,
\[
 |\alpha_{\sigma,i}-\sigma(z)|>N^{-12}.
\]

Let $\varepsilon'=\varepsilon/(48d_K)$. For each $\sigma$, choose a relatively compact neighborhood $U$ of $\sigma(z)$ and a nonnegative smooth compactly supported function $\psi$ on $X(1)(\mathbb C)$ such that $\psi\ge1$ on $U$ and $\int\psi\,d\mu<\varepsilon'/2$, where $\mu$ is the hyperbolic probability measure. Apply \cite[Corollary~1.8(1)]{COU} with $n=2$ and elementary divisors $(N,1)$,
\[
\frac1{e_N}\sum_{i=1}^{e_N}\psi(\alpha_{\sigma,i}) =\int\psi\,d\mu+o(1)<\varepsilon'
\]
for all sufficiently large $N$, depending on
$E_y,E_z,K$ and $\varepsilon$. Hence
\[
\#\{1\le i\le e_N:\alpha_{\sigma,i}\in U\}
\le\varepsilon'e_N.
\]

The summand defining $G_\sigma(N)$ equals $-\log|\alpha_{\sigma,i}-\sigma(z)|+O_{\sigma,U}(1)$ on $U$ and is bounded above outside $U$. As $\operatorname{Im}\tau\to\infty$ in the standard fundamental domain, the Fourier expansions of $j$ and $\Delta$ give
\[
-\log\!\left(
|\sigma(z)-j(\tau)|\,\|\Delta(\tau)\|
\right)
=-6\log\operatorname{Im}\tau+O_\sigma(1).
\]
For every remaining $N\in[Y/2,Y]$, we therefore obtain
\[
G_\sigma(N)
\le12\varepsilon'e_N\log N+O_{\sigma,U}(e_N).
\]
Summing over the $d_K$ embeddings, we obtain
\[
G_\infty(N)
\le12d_K\varepsilon'e_N\log N+O_{\varepsilon'}(e_N).
\]
Since $12d_K\varepsilon'<\varepsilon/2$, increasing $Y$
makes the error term at most
$(\varepsilon/2)e_N\log N$. Hence
$G_\infty(N)\le\varepsilon e_N\log N$.
This proves the lemma.
\end{proof}

\subsection{The global bound}\label{sec:global}

We retain the notation and assumptions of the preceding subsection.

We adapt the argument in \cite[proof of Theorem~9.1]{SplittingLowerBound}. Lemmas~\ref{ecadd:binary} and~\ref{ecadd:coprime-sieve} give the counting estimates for integer degrees. Let 
$\cS_{\mathrm{bad}}$ be the set of places where at least one curve has bad reduction.  After restricting these degrees, the ordinary contributions vanish, and the contributions from $\cS_0$, $\cS_{\mathrm{bad}}$, and the archimedean places are small compared with $e_N\log N$. We bound the remaining supersingular contributions using the lifting-level estimates at places with smaller residue fields and Proposition~\ref{ecadd:ss-incidence} at the other places. Comparing these bounds with the height identity gives the required number of places.

\begin{prop}\label{ecadd:height}
Assume that $E_y$ and $E_z$ have semistable reduction at every finite place of $K$. Then for every $N\ge2$, we have
\begin{equation}\label{ecadd:height-identity}
 \sum_{v\text{ finite}}I_v(N)+G_\infty(N)
 = 6 d_K e_N\log N+O(e_N\log\log(3N)).
\end{equation}

Furthermore, there is a fixed integer $M_{\mathrm{bad}}\ge1$ such that, whenever $N$ is not a square and $(N,M_{\mathrm{bad}})=1$, $$\sum_{v\in \cS_{\mathrm{bad}}}I_v(N)\ll e_N.$$
\end{prop}

\begin{proof}

By \cite[Theorem~3.2]{Autissier} and \cite[Corollary~2.2]{Charles},
\[
\sum_{v\text{finite}}I_v(N)+G_\infty(N)=d_Ke_N\bigl(6\log N-12\lambda_N\bigr) +O_{y,z,K}(e_N),
\] 
where
\[
\lambda_N=\sum_{\ell^a\parallel N} \frac{\ell^a-1}{\ell^{a-1}(\ell^2-1)}\log\ell \ll\log\log(3N).
\]
This shows \eqref{ecadd:height-identity}.

For the second assertion, semistability implies that for each $v\in \cS_{\mathrm{bad}}$, at least one of $|y|_v>1$ or $|z|_v>1$ holds. Suppose first that $|y|_v>1$. By \cite[Proposition~3.1 and equation~(3.4)]{Charles}, there exists an integer $m_v\ge1$ such that, whenever $N$ is not a square and $(N,m_v)=1$, we have
\[
I_v(N)\ll_v e_N
\max\{1,\log^+|z|_v\}.
\]

If $|y|_v\le1$,
\(E_y\) has potentially good reduction. Since potential good reduction is invariant under isogeny, every point in the Hecke orbit of $y$ is integral at $v$. Since $|z|_v>1$, we have $|z^{-1}|_v<1$, so $z^{-1}$ lies in the maximal ideal at $v$. Thus $[z:1]=[1:z^{-1}]$ reduces to $\infty=[1:0]$.
On the other hand, for every $\alpha\in|t_{N^*}y|$ we have $[\alpha:1]$ reduces to a point on the affine $j$-line. The closures of $z$ and the Hecke points therefore have no common point above $v$. Hence $I_v(N)=0$ for every $N$, and we may take $m_v=1$.

Since $\cS_{\mathrm{bad}}$ is finite, we may choose 
\begin{equation}
M_{\mathrm{bad}} =\prod_{v\in \cS_{\mathrm{bad}}}m_v. 
\end{equation}
Thus, for every nonsquare $N$ satisfying $(N,M_{\mathrm{bad}})=1$, summing the local estimates gives
\[
\sum_{v\in \cS_{\mathrm{bad}}}I_v(N)
\ll_{y,z,K} e_N.
\]

\end{proof}

\begin{lem}\label{ecadd:support-height}

Let $N\ge2$. If a common good place $v$ satisfies $I_v(N)>0$, then
\[
\log \Norm v\ll_{E_y,E_z,K}
N\log(2N)\log\log(3N).
\]
\end{lem}

\begin{proof}

If $\ell_v\mid N$, then $\log \Norm v\le d_K\log N$. Otherwise, \eqref{IvN-second} shows that $I_v(N)>0$ gives a cyclic isogeny of degree $N$ between $E_{y,v,0}$ and $E_{z,v,0}$. The assertion follows from Lemma~\ref{bounding-p-with-N}.

\end{proof}

\subsection{Bounding primes using appropriate isogeny degrees}

We first establish a lemma that allows us to restrict our attention to nonsquare isogeny degrees that are not divisible by certain prescribed primes. Unlike in the preceding results, the set of excluded degrees need not be negligible. Nevertheless, the remaining set is sufficiently large for our purposes.

\begin{lem}\label{ecadd:coprime-sieve}

Let $M\ge1$ be fixed, let $\mathcal R$ be a set of at most $r$ rational primes, and let $m=\operatorname{rad}(M\prod_{\ell\in\mathcal R}\ell)$. Then
\begin{gather*}
 \#\{N\in[Y/2,Y]:(N,m)=1,\ N\text{ is not a square}\}
 =\frac{\varphi(m)}m\frac Y2+O_M(2^r+\sqrt Y),\\
 \frac{\varphi(m)}m\gg_M\frac1{\log(r+2)}.
\end{gather*}
For every fixed $0<\eta<1$, the set on the left therefore has cardinality $\gg_M Y/\log(r+2)$, uniformly for $r\le(\log Y)^\eta$ and all sufficiently large $Y$.

\end{lem}

\begin{proof}

Inclusion--exclusion gives
\[
 \#\{N\in[Y/2,Y]:(N,m)=1\}=\frac{\varphi(m)}{m}\frac{Y}{2}+O_M(2^r).
\]
Removing the squares gives an extra error term $O(\sqrt Y)$.

Since $m$ is squarefree,
\[
\frac{\varphi(m)}{m}=\prod_{p\mid m}\left(1-\frac{1}{p}\right).
\]
The Euler product is minimized by taking $p$ to be the smallest available primes, so Mertens' estimate gives the lower bound for $\varphi(m)/m$.


The last assertion follows since
\[
2^r+\sqrt Y=o\!\left(\frac{Y}{\log(r+2)}\right)
\]
for all $r\le(\log Y)^\eta$ and sufficiently large $Y$ (depending only on $\eta$).

\end{proof}

We recall that $\cS_0 \subseteq \Sigma_K^{\rm{good}}$ is a finite set containing all common good places above $2,3$, and all common good places ramifying in $K/\Q$, and that $\cS_{\mathrm{bad}}  \subseteq \Sigma_K$ is the set of places where either $E_y$ or $E_z$ has bad reduction. Let
\[
\Omega(Y)=
\{v\notin \cS_0\cup \cS_{\mathrm{bad}}:
I_v(N)>0\text{ for some integer }N\in[Y/2,Y]\}.
\]
This set is finite and is contained in $\mathcal S_{E_y,E_z}$. Let $\Omega^{\rm ord}(Y),  \Omega^{\rm ss}(Y)\subseteq \Omega(Y)$ be the subsets of ordinary places, respectively supersingular places, in $\Omega(Y)$.

\begin{theorem}\label{ecadd:single-scale}

Assume that $E_y$ and $E_z$ have semistable reduction at every finite place of $K$ and that $y,z\notin\{0,1728\}$. For every $0<\eta<1/2$, there is a constant $Y_0$, depending only on $E_y,E_z,K,\cS_0$ and $\eta$, such that 
\[
 |\Omega(Y)|\ge (\log Y)^\eta
\]
for \(Y\ge Y_0\). For every place $v \in \Omega(Y)$, we have 
\begin{equation}\label{ecadd:norm-cutoff}
\Norm v \leq U(Y) :=\exp\bigl(CY\log(2Y)\log\log(3Y)\bigr),
\end{equation}
where $C$ depends only on $E_y,E_z$ and $K$.

\end{theorem}

\begin{proof}

The bound \eqref{ecadd:norm-cutoff} for norm of places in $\Omega(Y)$  follows directly from Lemma~\ref{ecadd:support-height}. 

Let $r=|\Omega(Y)|$, and suppose for a contradiction that 
\begin{align} \label{for-cont} r\le (\log Y)^\eta. \end{align}
Choose $\theta,b,\rho$, depending only on $\eta$, such that
\[
0 < \eta<\theta<\frac12,\qquad \frac12<b<1-\eta,\qquad 1<\rho<2b.
\]

Let $M_{\rm bad}$ be the fixed integer defined in Proposition~\ref{ecadd:height}. Let  
\[
M:=M_{\mathrm{bad}}\cdot \prod_{v\in \cS_0} \ell_v, 
\]
$$\mathcal A_{\Omega, M} (Y) := \{ N\in[Y/2,Y] : N \neq n^2, (N,M)=1, \mbox{ and $(N,\ell_v)=1$ for every $v\in\Omega(Y)$} \}.$$
Applying Lemma~\ref{ecadd:coprime-sieve} with $m = \mbox{rad} \left( M \, \Pi_{v\in\Omega(Y)} \ell_v \right)$, 
we obtain using \eqref{for-cont} that
\begin{equation}\label{eq:AY-lowerbound}
|\mathcal A_{\Omega, M} (Y)| \gg_M\frac{Y}{\log(r+2)}
\end{equation}
for all sufficiently large $Y$, depending only on $M$ and $\eta$.

Let
\[
\mathcal E^{\rm ord}(Y)=\{N\in\mathcal A_{\Omega, M}(Y):I_v(N)>0\text{ for some }v\in\Omega^{\rm ord}(Y)\}.
\]
For $N\in\mathcal A_{\Omega, M}(Y)$ and $v\in\Omega^{\rm ord}(Y)$, we have $(N,\ell_v)=1$, and $I_v(N)>0$ implies $\Phi_N(j(E_{y,v,0}),j(E_{z,v,0}))=0$. \Cref{ecadd:ordinary} therefore gives
\[
|\mathcal E^{\rm ord}(Y)| \le\sum_{v\in\Omega^{\rm ord}(Y)}\#\{N\in\mathcal A_{\Omega, M}(Y):I_v(N)>0\} \ll_\theta\frac{rY}{\log^\theta{(Y)}}.
\]

At each place $v\in\Omega^{\rm ss}(Y)$, let $h_v(Y) = \left\lceil C_0 \left( 1 + \frac{\log{Y}}{\log{q_v}} \right) \right\rceil$, 
and
\[
\mathcal E_1^{\rm ss}(Y)=\{N\in\mathcal A_{\Omega, M}(Y): A_{v,h_v(Y)}(N)\ne\emptyset \text{ for some }v\in\Omega^{\rm ss}(Y)\}.
\]
Then, by Lemma ~\ref{ecadd:ss-deep}, 
\[ |\mathcal E_1^{\rm ss}(Y)| \ll_\theta \frac{rY}{\log^{\theta}(3Y)}, \]
for all $Y \geq 3$.
 
 Let 
 \[
\mathcal E_2^{\rm ss}(Y)=\{N\in\mathcal A_{\Omega, M}(Y): I_v(N) > 0 \text{ for some }v\in\Omega^{\rm ss}(Y) \text{ such that  $q_v>Y^{4d_K}$} \}.
\]
For $Y > 8$, the condition $q_v>Y^{4d_K}$  implies $\ell_v>Y^4>8Y^3$, and using Proposition ~\ref{ecadd:large-support}, we have
\[
|\mathcal E_2^{\rm ss}(Y)| \ll_\theta \frac{rY}{\log^\theta{(3Y)}}.
\]

Let $\varepsilon=(\log Y)^{b-1}$, so that $\varepsilon\log Y=(\log Y)^b$. Since $r\le(\log Y)^\eta$ and $b+\eta<1$, this choice implies that the middle-depth contributions from at most $r$ supersingular places with $q_v\le(\log Y)^{4d_K}$ sum to $O_K(e_Nr(\log Y)^b)=o(e_N\log N)$ for the degrees retained below. Let $a_v(Y) = \left\lceil \frac{(\log{Y})^b}{\log \Norm v} \right\rceil $ as in Theorem~\ref{ecadd:ss-shallow} and 
 \[
\mathcal E_3^{\rm ss}(Y)=\{N\in\mathcal A_{\Omega, M}(Y): |A_{v,a_v(Y)}(N)|\ge\varepsilon e_N
\text{ for some }v\in\Omega^{\rm ss}(Y) \text{ with  $q_v \leq {(\log{Y})}^{4d_K}$} \}.
\]
Applying Theorem~\ref{ecadd:ss-shallow} at each of these places gives for sufficiently large $Y$,
\[
|\mathcal E_3^{\rm ss}(Y)|\ll_{K,b,\rho}\frac{rY}{\varepsilon(\log(3Y))^\rho}\ll_{K,b,\rho}\frac{rY}{(\log(3Y))^{\rho+b-1}}.
\]
Let $c_0=6d_K$. For each $v\in \cS_0$, apply Lemma~\ref{ecadd:fixed-good} with $\delta=c_0/(8(|\cS_0|+1))$, and apply Lemma~\ref{ecadd:arch} with parameter $c_0/8$. Then, for all but $O_{E_y,E_z,K,\cS_0,\theta}(Y/(\log Y)^\theta)$ integers $N\in\mathcal A_{\Omega,M}(Y)$, we have
\begin{equation}\label{eq:S0-upper}
\sum_{v\in \cS_0}I_v(N)+G_\infty(N)
\le \frac{c_0}{4}e_N\log N.
\end{equation} 
Let
\[
\begin{aligned}
\mathcal E(Y) ={}&\mathcal E^{\rm ord}(Y) \cup\mathcal E_1^{\rm ss}(Y) \cup\mathcal E_2^{\rm ss}(Y) \cup\mathcal E_3^{\rm ss}(Y)\\ &{}\cup \left\{ N\in\mathcal A_{\Omega,M}(Y): \sum_{v\in \cS_0}I_v(N)+G_\infty(N) >\frac{c_0}{4}e_N\log N \right\}.
\end{aligned}
\]
Combining the bound for the exceptional set and using  \eqref{for-cont}, since $\theta>\eta$, $\rho>1$, and $b>\eta$, we get
\[
\begin{aligned}
|\mathcal E(Y)|
&\ll_{E_y,E_z,K,\cS_0,\theta,b,\rho}
\frac{(r+1)Y}{(\log(3Y))^\theta}+\frac{rY}{(\log(3Y))^{\rho+b-1}}\\
&\ll \frac{Y}{(\log(3Y))^{\theta-\eta}}+\frac{Y}{(\log(3Y))^{\rho+b-1-\eta}}
=o\!\left(\frac{Y}{\log(r+2)}\right)
\end{aligned}
\]
uniformly for $r\le(\log Y)^\eta$.

Thus, by \eqref{eq:AY-lowerbound}, for sufficiently large $Y$,
\begin{equation}\label{eq:lower-exceptional-set-G}
 \left| \mathcal A_{\Omega,M}(Y)\setminus \cE(Y) \right| \gg_M \frac{Y}{\log(r+2)}.
\end{equation}

Now, using Proposition \ref{ecadd:height}, for all $N\ge2$,
\begin{equation}\label{ecadd:height-identity-2}
 \sum_{v\text{ finite}}I_v(N)+G_\infty(N)
 =c_0e_N\log N+O(e_N\log\log(3N)).
\end{equation}

Furthermore, for  $N\in \mathcal A_{\Omega,M}(Y)$, 
\begin{align} \label{eq:Sbad-upper} \sum_{v \in \cS_{\rm bad}} I_v(N) \ll e_N \end{align}
by the second statement of
Proposition~\ref{ecadd:height}.  
Combining \eqref{eq:S0-upper} and \eqref{eq:Sbad-upper} with \eqref{ecadd:height-identity},  we have for sufficiently large $Y$ and for every $N\in\mathcal A_{\Omega,M}(Y)\setminus\mathcal E(Y)$,
\begin{equation}\label{ecadd:residual-mass}
\sum_{v\in\Omega(Y)}I_v(N)\ge\frac{c_0}{2}e_N\log N.
\end{equation}

Fix $N\in\mathcal A_{\Omega,M}(Y)\setminus\mathcal E(Y)$. Since $N\notin\mathcal E^{\rm ord}(Y)$, we have $I_v(N)=0$ for every $v\in\Omega^{\rm ord}(Y)$.

Let $v\in\Omega^{\rm ss}(Y)$ satisfy $q_v\le(\log Y)^{4d_K}$. For sufficiently large $Y$, we have $a_v(Y)<h_v(Y)$. Since $N$ lies outside both $\mathcal E_3^{\rm ss}(Y)$ and $\mathcal E_1^{\rm ss}(Y)$, monotonicity gives for $N\in \mathcal A_{\Omega,M}(Y) \setminus \cE(Y)$ that
\[
|A_{v,n}(N)|\le
\begin{cases}
e_N,&0\le n<a_v(Y),\\
\varepsilon e_N,&a_v(Y)\le n<h_v(Y),\\
0,&n\ge h_v(Y),
\end{cases}
\]
By \eqref{ecadd:local-length} and the definitions of $a_v(Y)$ and $h_v(Y)$,
\[
I_v(N)\le12e_N\log q_v\bigl(a_v(Y)+\varepsilon h_v(Y)\bigr)\ll_K e_N\bigl((\log Y)^b+\varepsilon\log Y\bigr)\ll_K e_N(\log Y)^b,
\]
where the last bound uses $\varepsilon\log Y=(\log Y)^b$. Summing over the small places and using \eqref{for-cont}, we obtain
\[
\sum_{\substack{v\in\Omega(Y)\\q_v\le(\log Y)^{4d_K}}}I_v(N)\ll_K e_Nr(\log Y)^b\ll_K e_N(\log Y)^{b+\eta}.
\]
Since $b+\eta<1$ and $N\in[Y/2,Y]$, increasing $Y_0$ gives
\begin{equation}\label{eq:IoN-first-upper}
\sum_{\substack{v\in\Omega(Y)\\q_v\le(\log Y)^{4d_K}}}I_v(N)\le\frac{c_0}{4}e_N\log N.
\end{equation}
Now let $v \in \Omega^{\rm ss}(Y)$ satisfy $(\log Y)^{4d_K} < q_v \le Y^{4d_K}$. Since $N\notin\mathcal E_1^{\rm ss}(Y)$, we have $A_{v,h_v(Y)}(N)=\emptyset$.  By monotonicity and \eqref{ecadd:local-length},
\[
I_v(N)\ll h_v(Y)\log q_v\,|A_{v,0}(N)|\ll |A_{v,0}(N)| \log{Y}.
\]
Using Proposition~\ref{ecadd:ss-incidence}, and the bound  $\ell_v\ge q_v^{1/d_K}>(\log Y)^4$ which holds when $q_v > (\log{Y})^{4 d_K}$,
we get
\begin{align}
\sum_{N\in\mathcal \mathcal \mathcal{A}_{\Omega, M}(Y) \setminus \cE(Y)} \sum_{\substack{v\in\Omega(Y)\\ (\log Y)^{4d_K}<q_v\le Y^{4d_K}}}I_v(N)
&\ll \log Y \sum_{\substack{v\in\Omega^{\rm ss}(Y)\\ 
(\log Y)^{4d_K}<q_v\le Y^{4d_K}}} \sum_{\substack{Y/2\le N\le Y\\(N,\ell_v)=1}} |A_{v,0}(N)| \nonumber\\
&\ll r\log Y \left( \frac{Y^2}{(\log Y)^4} +\frac{Y^{3/2}}{(\log Y)^2}+Y+1 \right) \nonumber\\
&\ll \frac{rY^2}{(\log Y)^3} =o\!\left(\frac{Y^2\log Y}{\log(r+2)}\right).
\label{eq:I0N-second-upper}
\end{align}
since $r \leq \log^\eta{Y}$ by hypothesis.

On the other hand, using \eqref{ecadd:residual-mass} and
\eqref{eq:IoN-first-upper}, and the fact that $I_v(N)=0$ for $N \in\mathcal \mathcal \mathcal{A}_{\Omega, M}(Y) \setminus \cE(Y)$ and $q_v>Y^{4d_K}$, we have
\[
\sum_{N\in\mathcal \mathcal \mathcal{A}_{\Omega, M}(Y) \setminus \cE(Y)} \sum_{\substack{v\in\Omega(Y)\\ (\log Y)^{4d_K}<q_v\le Y^{4d_K}}}I_v(N) \ge\frac{c_0}{4}\sum_{N\in\mathcal \mathcal \mathcal{A}_{\Omega, M}(Y) \setminus \cE(Y)} e_N\log N \gg\frac{Y^2\log Y}{\log(r+2)},
\]
where the last inequality follows from
\eqref{eq:lower-exceptional-set-G}.
This contradicts \eqref{eq:I0N-second-upper}
and proves the theorem.
\end{proof}

\begin{theorem}\label{ecadd:main}
Let $E,E'$ be elliptic curves over a number field $K$, and let $\mathcal S_{E,E'}(x)$ denote the set of their common good places of norm at most $x$ with geometrically isogenous reductions, as in the introduction. For every $0<\eta<1/2$, there are constants $c>0$ and $x_0$, depending on $E,E',K$, and $\eta$, such that
\[
 |\mathcal S_{E,E'}(x)|\ge c(\log\log x)^\eta \qquad(x\ge x_0).
\]

\end{theorem}

\begin{proof}

For this proof only, we use the notation 
\[
\mathcal S_{E_1,E_2, F}(x):=\{v\in \Sigma_F^{\rm good}: \Norm_{F/\Q}(v) \le x, (E_1)_{v, 0}\sim (E_2)_{v, 0}\}.
\]
where $E_1$ and $E_2$ are elliptic curves over the number field $F$. Then, under this notation, we have  $\mathcal S_{E,E'}(x)=\mathcal S_{E,E', K}(x)$.

If $E$ and $E'$ are geometrically isogenous, their reductions are geometrically isogenous at every common good place, and the prime ideal theorem proves the assertion. Otherwise, choose a finite extension $L/K$ and semistable elliptic curves $E_y,E_z/L$, that are $L$-isogenous to $E_L,E'_L$, the base change of $E$ and $E'$ to $L$, respectively, with $y,z\notin\{0,1728\}$. For an elliptic curve with $j$-invariant $0$ or $1728$, one can choose an isogenous curve with a non-maximal CM order. 

Hence, we can apply Theorem~\ref{ecadd:single-scale} with $L$ in place of $K$, and
\[
 Y=\frac{\log x} {C'\log\log x\,\log\log\log x},
\]
where $C'$ is a sufficiently large fixed constant. Then \eqref{ecadd:norm-cutoff} gives $U(Y)\le x$, and $\log Y\sim\log\log x$. Consequently,
\[
|\mathcal S_{E_y,E_z, L}(x)|\ge |\Omega(Y)| \gg(\log\log x)^\eta.
\]

Discard the places of $L$ lying above $\cS_0$ or above a place of $K$ where at least one of $E,E'$ has bad reduction. The number of such places is $O_{E,E',K}(1)$. Let $w$ be a remaining place counted by $\mathcal S_{E_y,E_z, L}(x)$ and let $v$ be a place of $K$ below $w.$ The isogenous $E_L \to E_y$ and $E'_L \to E_z$ specialize at $w$, so the reductions of $E_L$ and $E'_L$ at $w$ are isogenous over $k_w$. These reductions are obtained from these of $E$ and $E'$ at $v$ by extending scalars from $k_v$ to $k_w$, and hence the reductions at $v$ are isogenous over $\overline{k}_v$. Since $v \mid w$, then $N_{K/\Q}(v)\le N_{L/\Q}(w)$. Since at most $[L:K]$ places of $L$ lie above each place of $K$, the number of places obtained over $K$ is at least the number obtained over $L$ divided by $[L:K]$. Thus for $x$ sufficiently large (depending on $E, E', K, \cal S_0$, and $\eta$), we have  
\[
 |\mathcal S_{E,E', K}(x)| \ge \frac{1}{[L:K]}|\mathcal S_{E_y,E_z, L}(x)|-O_{E, E', K}(1) \gg(\log\log x)^\eta.
\]
\end{proof}

\bibliographystyle{alpha}
\bibliography{references.bib}
\end{document}